\UseRawInputEncoding
\documentclass[11pt, a4paper]{article}

\usepackage{hyperref}
\newcommand{\address}[1]{%
  \AtEndDocument{%
    \par\bigskip
    \noindent{\footnotesize\scshape #1\par}%
  }%
}

\newcommand{\email}[1]{%
  \AtEndDocument{%
    \nobreak\noindent{\footnotesize
      \textit{Email address: }%
      \href{mailto:#1}{\nolinkurl{#1}}\par}%
  }%
}

\usepackage[utf8]{inputenc}
\usepackage[utf8]{inputenc}
\usepackage{pgfplots}
\pgfplotsset{compat=1.18}
\usepackage[T1]{fontenc}
\usepackage[utf8]{inputenc}
\usepackage{amsfonts}
\usepackage{hyperref}
\usepackage[normalem]{ulem}
\usepackage{bbm}
\usepackage{amsmath}
\usepackage{newunicodechar}
\newunicodechar{。}{.}
\usepackage{newunicodechar}
\newunicodechar{，}{,}
\usepackage{amssymb}
\usepackage{enumerate}
\usepackage{mathtools}
\usepackage{tikz}
\usepackage{tikz-cd}
\usepackage{xcolor}
\usepackage{amsthm}
\usepackage{amsthm}
\usepackage{pdflscape}
\usepackage{pgfplots}
\usepackage{mathrsfs}
\usepackage{geometry}
\usepackage{cleveref}
\usepackage{todonotes}
\usepackage{adjustbox}
\usepackage{relsize}
\usepackage[bbgreekl]{mathbbol}
\usepackage{amsfonts}

\usepackage[
    backend=biber,
    style=alphabetic,
    maxbibnames=99,
    maxcitenames=99,
    maxalphanames=99
]{biblatex}
\usepackage{epigraph}
\DeclareSymbolFontAlphabet{\mathbb}{AMSb}
\DeclareSymbolFontAlphabet{\mathbbl}{bbold}

\newcommand{\cC}{\mathcal{C}}
\newcommand{\cD}{\mathcal{D}}
\newcommand{\cE}{\mathcal{E}}
\newcommand{\cF}{\mathcal{F}}
\newcommand{\cG}{\mathcal{G}}
\newcommand{\cH}{\mathcal{H}}
\newcommand{\cI}{\mathcal{I}}
\newcommand{\cJ}{\mathcal{J}}
\newcommand{\cK}{\mathcal{K}}
\newcommand{\cL}{\mathcal{L}}
\newcommand{\cM}{\mathcal{M}}
\newcommand{\cN}{\mathcal{N}}

\newcommand{\cP}{\mathcal{P}}
\newcommand{\cQ}{\mathcal{Q}}
\newcommand{\cR}{\mathcal{R}}
\newcommand{\cS}{\mathcal{S}}
\newcommand{\cT}{\mathcal{T}}

\newcommand{\N}{\mathbb{N}}
\newcommand{\Einf}{\mathbb{E}_{\infty}}
\newcommand{\Z}{\mathbb{Z}}
\newcommand{\R}{\mathbb{R}}
\newcommand{\OO}{\mathcal{O}}

\newcommand{\CC}{\mathcal{C}}
\newcommand{\DD}{\mathcal{D}}
\newcommand{\llog}{\mathbf{Log}}

\newcommand{\ani}{\mathbf {Ani}}
\newcommand{\SH}{\mathbf {SH}}

\newcommand{\msp}{\mathbf {MSp}}

\newcommand{\adm}{{\rm adm}}
\newcommand{\smlsm}{\mathbf{SmlSm}}

\newcommand{\spec}{{\rm Spec}}

\newcommand{\spf}{{\rm Spf}}
\newcommand{\spa}{{\rm Spa}}

\newcommand{\cat}{\mathbf{Cat}_{\infty}}

\newcommand{\F}{\mathscr{F}}

\newcommand{\colim}{{\rm colim}}

\newcommand{\map}{{\rm Map}}

\newcommand{\Fun}{{\rm Fun}}

\newcommand{\shv}{\mathbf{Shv}}

\newcommand{\Mod}{\mathbf {Mod}}

\newcommand{\Spt}{\mathbf {Sp}}

\newcommand{\alg}{\mathbf{CAlg}}

\newcommand{\et}{{\rm \Acute{e}t}}
\newcommand{\Nis}{{\rm Nis}}

\newcommand{\prismcrys}{\mathbf{Crys}_{\Prism}}

\newcommand{\Gm}{\mathbb G_{ m}}

\newcommand{\fil}{{\rm Fil}}
\newcommand{\filn}{{\rm Fil}_{\mathcal{N}}}

\newcommand{\sym}{{\rm Sym}}

\newcommand{\SSS}{\mathbb S}

\newcommand{\prl}{\mathbf{Pr}_L}

\newcommand{\solid}{\Box}

\newcommand{\cring}{\mathbf{ACAlg}}

\newcommand{\sch}{\mathbf{Sch}}

\newcommand{\Prism}{\mathbbl{\Delta}}

\newcommand{\Sm}{\mathbf{Sm}}
\newcommand{\Sch}{\mathbf{Sch}}
\newcommand{\lschdiv}{{\rm l}\Sch^{\rm fp, div}}

\newcommand{\Aone}{{{\mathbb A}^1}}
\newcommand{\Pone}{{{\mathbb P}^1}}

\newcommand{\ruichuan}[1]{\begin{color}{purple}{#1}\end{color}}

\newcommand{\dNis}{\mathrm{dNis}}

\newcommand{\Th}{\mathrm{Th}}

\newcommand{\corr}{\mathbf{Corr}}
\newcommand{\PS}{\mathbf{PS}}

\theoremstyle{plain}
\newtheorem{thm}{Theorem}[section]
\newtheorem{cor}[thm]{Corollary}
\newtheorem{prop}[thm]{Proposition}
\newtheorem{lem}[thm]{Lemma}
\newtheorem{conj}[thm]{Conjecture}

\newtheorem{defnprop}[thm]{Definition-Proposition}
\theoremstyle{definition}
\newtheorem{defn}[thm]{Definition}

\newtheorem{rmk}[thm]{Remark}

\newtheorem{exmp}[thm]{Example}

\newtheorem{cons}[thm]{Construction}
\newtheorem{consprop}[thm]{Construction-Proposition}
\newtheorem{consdef}[thm]{Construction-Definition}

\theoremstyle{remark}

\tikzcdset{
  every diagram/.append style={/tikz/scale=1.2, /tikz/transform shape},
  row sep=large,
  column sep=large
}

\author{Ruichuan Zhang}
\address{Università degli Studi di Milano, Italia}
\email{ruichuan.zhang@unimi.it}
\date{\ }
\makeatletter
\let\c@equation\c@thm
\makeatother
\numberwithin{equation}{section}
\title{Grothendieck's six-functor formalism for non-$\mathbb A^1$-invariant motivic theory}
\begin{document}
\maketitle
\vspace{-5.0em}
\epigraph{
    \textit{Manufacture created the machines through which
    modern industry abolished handicraft and manufacture
    in the branches of production it first took over.}
}{
    --- Karl Marx, \textit{Capital}, Vol.~I, Ch.~15, \S\,1
}
\vspace{-2.0em}
\begin{abstract}
In this paper, we construct a  six-functor formalism for motivic spectra in the sense of Annala-Hoyois-Iwasa, which   satisfies all desired properties.  As an application, we study the $p$-adic cohomology theory via the motivic six-functor formalism. We show that the motivic six-functor formalism is compatible with Kipp's six-functor formalism for syntomic cohomology.
\end{abstract}

\tableofcontents
\addtocontents{toc}{\protect\setcounter{tocdepth}{1}}
\section{Introduction}
Voevodsky's motivic homotopy theory is a central tool for studying algebraic invariants of schemes. In this theory, we treat schemes up to $\mathbb A^1$-homotopy just like classical topology, where we identify the  unit interval with a point up to homotopy equivalence. From this point of view, we can emulate the methods in homotopy theory to construct the $\infty$-category $\mathbf{SH}(X)$ of $\mathbb A^1$-invariant motivic sheaves on smooth schemes lying over a base scheme $X$; therefore, using this category, it is often possible  to translate  techniques and insights from topology to algebraic geometry.\\
 Unlike algebraic topology, the $\mathbb A^1$-contractibility of motives leads to many limitations. By the work of Morel-Voevodsky\cite{MV99}, Ayoub\cite{ayoub2006these}, and Cisinski-D\'eglise\cite{Cisinski_2019}, the motivic homotopy theory admits a six-functor formalism; a crucial input of the construction is the so called \textit{localization principle}, see \cite[Theorem 2.21]{MV99}. An immediate   consequence  of the localization principle in motivic homotopy theory is that  $\mathbb A^1$-locally we cannot see  nilpotent information of schemes, i.e., there is always an equivalence $\mathbf{SH}(X)\simeq\mathbf{SH}(X_{\rm red})$.
On the other hand, the Artin-Schreier sequence  shows that there is no (\'etale) integral $\mathbb A^1$-motive
 on any $\mathbb F_p$-scheme.
Consequently, many  invariants arising in geometry and arithmetic—including topological Hochschild homology (THH), crystalline and prismatic cohomology, and algebraic 
$K$-theory on non-regular bases—are not 
$\mathbb A^1$-invariant.\\
There are two possible ways to enlarge the motivic homotopy category to accommodate a wider
range of  invariants of interest while also preserving the same flavor as Voevodsky's motivic theory: one is to pass to logarithmic geometry. Binda-Park-{\O}stvaer 
established log motivic homotopy theory, in which they replace the affine line $\mathbb A^1$ by the "log line" $\Box:=(\mathbb P^1,\infty)$ as the contractible interval, c.f., \cite{binda2025logarithmicmotivichomotopytheory}. In this framework, we can successfully study many non-$\mathbb A^1$-invariant cohomological objects; another way is to consider $\mathbb P^1$-homotopy instead of $\mathbb A^1$-homotopy. Annala-Hoyois-Iwasa constructed the theory of motivic spectra, in which they developed the motivic theory starting from sheaves with elementary blow-up excision, and then formally inverted the projective line $\mathbb P^1$, c.f., \cite{annala2025motivicspectrauniversalityktheory}. In both formalisms, the affine line is no longer contractible.
\subsection{Motivic six-functor formalism}
Recall that  a Nisnevich sheaf $\cF:\Sm_{/S}^{\rm op}\rightarrow\Spt$ is said to \textit{admit elementary blow-up excision} if, for any closed immersion $i:Z\rightarrow X$ in $\Sm_{/S}$, the following commutative diagram
$$\begin{tikzcd}
\cF(X) \arrow[r] \arrow[d] & \cF(Z) \arrow[d] \\
\cF({\rm Bl}_ZX) \arrow[r] & \cF(E)          
\end{tikzcd}$$
is a pullback square. The $\infty$-category of motivic spectra $\mathbf{MS}(S)$ is defined as the one obtained by formally inverting the reduced projective line $\mathbb P^1/\infty$ in the $\infty$-category $\shv_\Nis^{\rm ebue}(\Sm_{/S},\Spt)$ of Nisnevich sheaves admitting elementary blow-up excisions.\\
In the first part of this paper, we construct a six-functor formalism for the theory of motivic spectra $S\mapsto\mathbf{MS}(S)$, in the sense of Annala-Hoyois-Iwasa, c.f., \cite{annala2025motivicspectrauniversalityktheory}. The localization principle can fail in $\mathbf{MS}$. For a closed immersion $i:Z\rightarrow S$ of derived schemes with  open complement $U$, the induced sequence $$\mathbf{MS}(Z)\stackrel{i_*}\rightarrow \mathbf{MS}(S)\stackrel{j^*}\rightarrow \mathbf{MS}(U)$$  of presentable stable $\infty$-categories need not be exact. In fact, the lack of the localization principle is not an issue but a feature: the localization implies that the motivic categories are insensitive to nilpotent thickening, while almost all invariants of interest in geometry, such as algebraic $K$-theory and prismatic cohomology, are not invariant under nilpotent thickening. In this part, the main difficulty is bypassing the localization principle.\\
There are also auxiliary models for the theory of motivic spectra; one of these is provided via Tang’s universal construction， constructed in his PhD thesis \cite{tang2026mathbfp1motivicgysinmap}. There is a universal theory for $\mathbb P^1$-homotopy theory $\PS:S\mapsto\PS(S)$, which is the initial object in the $\infty$-category of "non-$\mathbb A^1$-homotopy theories". In particular, there is a natural colimit-preserving symmetric monoidal functor $\PS(S)\rightarrow\mathbf{MSp}(S)$, and it factors through the $\mathbb P^1$-stabilization $\msp(S):=\PS(S)[(\mathbb P^1/\infty)]$ of the source. One can show that the induced functor $\msp(S)\rightarrow\mathbf{MS}(S)$ is an equivalence, see Theorem\autoref{sdfghfdsgcvzcxvbngcv}. For the sake of universality, we prefer to write the motivic category $\mathbf{MS}(S)$ as $\msp(S)$ instead. The following is the main result.
\begin{thm}[Theorem\autoref{existenceof6ff},Corollary\autoref{sdfcghfddscx},Proposition\autoref{sdfghdfsazxcsddfxcvrsdfzxsdf},Corollary\autoref{sdfgfdsfdaZxcvgfdf}]
Let $E_{\rm clft}$ be the collection of classically locally finite type maps of derived schemes.
There is a  six-functor formalism $$\msp^*_!:\corr(\sch,E_{\rm clft})\rightarrow\prl^{\rm stab}, S\mapsto\msp(S),$$
such that
\begin{enumerate}
    \item $\msp^*:\sch^{\rm op}\rightarrow\alg(\prl^{\rm stab})$ is a sheaf in the Nisnevich topology;
    \item For any open immersion $j:U\rightarrow S$, there is a natural equivalence $j_!\simeq j_\sharp$, where $j_\sharp$ is the left adjoint of $j^*$;
    \item  For any closed immersion $i:Z\rightarrow S$, there is a canonical equivalence $i_!\simeq i_*$.
\end{enumerate}
Moreover, this six-functor formalism satisfies  the following properties:
\begin{enumerate}
      \item  
    A smooth map is cohomologically smooth. If $f$ is smooth, the natural map
    $$f^*\cF\otimes f^!1_S\stackrel{\simeq}\rightarrow f^!\cF$$
    is an equivalence for any $\cF$. Moreover, there is a canonical equivalence $f^!1_S\simeq\Th_X(\Omega_{X/S})$.
    \item A proper map is weakly cohomologically proper.  For any proper map $f:X\rightarrow S$, there is a natural equivalence $f_!\simeq f_*$;
    \item The Atiyah duality holds. For any smooth proper map $f:X\rightarrow S$, $f_\sharp 1_X$ is dualizable in $\msp(S)$. More precisely, if $E\in{\rm K}_0(X)$ is a virtual vector bundle over $X$, the dual of $\Th_X(E)$ is equivalent to $\Th_X(-E-\Omega_{X/S})$. In particular, we have  $$(f_\sharp 1_X)^\vee\simeq\Th_X(-\Omega_{X/S}).$$ 
\end{enumerate}
\end{thm}
 \subsection{Integral $p$-adic cohomologies}
Niklas  Kipp defined a version of the theory of coefficients for prismatic cohomology and syntomic cohomology in his PhD thesis \cite{kipp2026sixfunctorformalismsyntomiccohomology}, using the solid analytic geometry due to Clausen-Scholze \cite{scholze2019condensed}, \cite{solidgeometry}.
 This can be realized as an analytification of Bhatt-Lurie's stacky approach to $p$-adic cohomology theory \cite{bhatt2022absoluteprismaticcohomology}, \cite{bhatt2022prismatizationpadicformalschemes}. For a $p$-adic derived formal scheme $S$, there are analytic stacks
 $$S^{\Prism,\solid}, {\ } S^{\cN,\solid}, {\ } S^{\rm syn,\solid},$$
 We denote their derived categories by
 $$\prismcrys^\solid(S):=\mathbf{D}(S^{\Prism,\solid}), {\ } \textbf{Gauge}_\Prism^\solid:=\mathbf{D}(S^{\cN,\solid}), {\ } \textbf{F-Gauge}_\Prism^\solid(S):=\mathbf{D}(S^{\rm syn,\solid}),$$
 and call them the $\infty$-categories of \textit{solid prismatic crystals, solid prismatic gauges,} and \textit{solid prismatic F-gauges}, respectively. A feature of the analytic definition of coefficients is that there are "motivic" six-functor formalisms for them. By the universality of $\msp$, for a derived scheme $S$, there are natural functors 
 $$\Psi^\Prism_S:\msp(S)\rightarrow \prismcrys^{\solid}(S^\wedge_p),$$
 $$\Psi^\cN:\msp(S)\rightarrow \textbf{Gauge}_\Prism^{\solid}(S^\wedge_p),$$
 $$\Psi^{\rm syn}:\msp(S)\rightarrow \textbf{F-Gauge}_\Prism^{\solid}(S^\wedge_p).$$
 We have the following result.
 \begin{thm}[Theorem\autoref{asdfghfdsaZXvgfdsczsv}]
The functors above induce maps of six-functor formalisms.
 \end{thm}
\subsection{Convention}
\subsubsection{Conventions in set theory and higher categories}
In this paper, we will freely use the language of \textit{$\infty$-categories}, and set-theoretic issues naturally arise. To this end, we establish some conventions to ensure that  our operations 
are logically legal.
\begin{itemize}
    \item We employ \textit{Zermelo-Fraenkel set theory with the Axiom of Choice} (ZFC for short).
    We do not assume any other  statement that is consistent with  but  unprovable within ZFC.
   \item  Throughout this paper, we fix two regular cardinals
    $\kappa\textless \kappa'$. A set $X$ whose cardinality is smaller than $\kappa$ is called a "small set"; otherwise, if it is less than $\kappa'$, we call it a "large set". Sets with cardinalities larger than $\kappa'$ are not considered.
    \item 
    Unless otherwise stated, all topological, algebraic, and geometric objects are assumed to be small.  All $\infty$-categories are small $\infty$-categories, except for subcategories of  $\cat$, the $\infty$-category of small  $\infty$-categories, which are  large. All limits and colimits are formed only  for small index $\infty$-categories.
    \item Unless otherwise stated, $\infty$-categories mean $(\infty,1)$-categories. By ordinary categories or $1$-categories, we mean the nerves of categories. 
\end{itemize}
\subsubsection{Conventions in geometry}
We will work in the framework of derived algebraic geometry developed by Lurie, built by animated rings. We refer to \cite{lurie2004derived} and \cite{lurie2018spectral} for readers. The following assertions are our conventions.
\begin{itemize}
    \item Classical, derived, and spectral  schemes and  formal schemes  are assumed to be quasi-separated and quasi-compact. Prestacks and stacks are arbitrary.
    \item A map $f:X\rightarrow Y$ of derived schemes is said to be a \textit{closed immersion} if it is a closed immersion after taking the classical truncation. \textit{We do not require a closed immersion to be locally of almost finite presentation}. A closed immersion of animated rings $f:R\rightarrow A$ can be written as  a filtered colimit  $A\simeq\colim A_j$, such that each $A_i$ is a finitely presented closed immersion over $R$, and the transition maps are finitely presented closed immersions.
    \item A map $f:X\rightarrow Y$ of derived schemes is said to be a \textit{proper map} if it is proper after taking the classical truncation.  \textit{A proper map is not necessarily locally of almost finite presentation}.
    \item A map $f:X\rightarrow Y$ of derived schemes is said to be a \textit{projective map} if it factors through a closed immersion $X\rightarrow\mathbb P^n_Y$. Same as before,\textit{ a projective map is not necessarily locally of finite presentation}. We must point out that \textit{projectivity is not a $\pi_0$-property}: even if the classical truncation  is projective in the classical sense, the original map might still not be.
    \item A map $f:X\rightarrow Y$ of derived schemes is said to be a \textit{quasi-projective map} if it factors through an open immersion $j:X\rightarrow\overline{X}$ followed by a projective map $\overline{f}:\overline{ X}\rightarrow Y$.
    \item  A map $f:X\rightarrow Y$ of derived schemes is said to be  \textit{classically locally of finite type} if, locally on  both source and target, $f$ can be written as a map $\spec A\rightarrow\spec B$, such that the induced map $\pi_0 B\rightarrow\pi_0 A$ is finitely generated. One can see that $f$ is classically locally of finite type if and only if it is locally quasi-projective.
\end{itemize}
\subsection{Acknowledgement}
I thank Federico Binda for his encouragement and many helpful comments, and especially for pointing out a gap in the original proof of Theorem\autoref{xmjsnzcbnxszxsvg}. I am grateful to Ryomei Iwasa for carefully checking the details of the proofs in \autoref{sabbhnmhgvbnjhjgvbnjkjh}, and to Marc Hoyois for correcting some of my misunderstandings about the general framework of six-functor formalisms and for pointing out several errors in \autoref{cxvbdbxfhjjknmbvhj}. I also thank Doosung Park, Longke Tang, Qixiang Wang, and Xiangsheng Wei for their help.\\
One of the original aims of this project was to understand
the comparison between $\mathbf{MS}$  and  $\mathbf{LogSH}$, and to attempt to prove their equivalence. The six-functor formalism for $\mathbf{MS}$ can be used to produce higher coherence for Gysin compositions, which is the key input for defining Thom cubes of log schemes. Furthermore, one can use this to define the realization of log schemes in $\mathbf{MS}$ if the functoriality of Thom cubes has been proven.
While this project was in progress, a proof of the equivalence was produced by a large language model.
Doosung Park subsequently worked through the argument and provided a more human-friendly proof in \cite{park2026motivicspectralogarithmic}. In view of this, I have decided to release the part of this project concerning the six-functor formalism and its applications to $p$-adic cohomology as a separate preprint. I still hope that the six-functor formalism
developed here will lead to an alternative proof of the logarithmic comparison.
\subsection{AI disclosure}
This paper was generated by a human. ChatGPT Plus was used to verify the proofs of Proposition\autoref{dfgdrseasdxfdsdffgdsxcx} and Theorem\autoref{xmjsnzcbnxszxsvg}. Proposition\autoref{scxvbngfdszxdscxcvbgdfscxzcxxvgf} and Proposition\autoref{xcvbgfddxzcgbvcxfgbv} were proven with the assistance of AI.

\addtocontents{toc}{\protect\setcounter{tocdepth}{2}}

\section{Motivic categories}\label{cxvbdbxfhjjknmbvhj}
In this section, we will review basic constructions in non-$\mathbb A^1$ motivic theories from an axiomatic point of view, developed by Tang \cite{tang2026mathbfp1motivicgysinmap}. The main result of this section is Proposition\autoref{scxvbngfdszxdscxcvbgdfscxzcxxvgf}, which states that the theory of motivic spectra $\mathbf{MS}$ of Annala-Hoyois-Iwasa coincides with the $\mathbb P^1$-invertible version of the universal motivic theory $\msp$ characterized by Tang's axioms. However, the results in this section will not be used in subsequent arguments; readers may skip this section and simply treat $\mathbf{MSp}$ as $\mathbf{MS}$ in the sections that follow.
\subsection{Tang's axioms for $\mathbb P^1$-motives}
In this subsection, we review Tang's construction of the motivic category $\PS_\cP(S)$ for a derived scheme, introduced in \cite{tang2026mathbfp1motivicgysinmap}. The construction starts from a general Cartesian fibration of  detecting categories $\Sch\ni S\mapsto\mathcal P_S$, where $\cP_S$ is a subcategory of $\sch_{/S}$ that satisfies the conditions listed in \cite[Definition 2.1]{tang2026mathbfp1motivicgysinmap}, which is called a \textit{motivic setup}. Motivic theories are certain sheaf theories associated with $\cP$.\\
However, in this paper, we will only use the smooth setup
$S\mapsto \Sm_{/S}$. To reduce the reading burden, we will no longer revisit the concept of motivic setup, and all motivic theories are assumed to be defined for smooth schemes.\\
Let us recall Tang's axioms for non-$\mathbb A^1$-invariant motivic homotopy theory.
\begin{defnprop}\cite[Section 2.1]{tang2026mathbfp1motivicgysinmap}\label{sadxfdsXZgfvcxzfdczx}
There is a presentable $\infty$-category $\mathbf{PMotG}$,
whose objects are pairs $(\cD,\{\sigma_{(S,\cL)}\})$, where:
\begin{enumerate}
    \item $\cD$
    is in $\Fun^{\rm acc}(\Sch^{\rm op},\alg(\prl^{\rm stab}))_{\shv^{\rm ebue}_{\Nis}(\Sm_{-},\Spt)/}$, and 
    for any  map $f:X\rightarrow S$ in $\Sm_{/S}$, the commutative diagram
    $$\begin{tikzcd}
{\shv^{\rm ebue}_{\Nis}(\Sm_{/S},\Spt)} \arrow[d, "f^*"'] \arrow[r, "L_S"] & \cD(S) \arrow[d, "f^*"] \\
{\shv^{\rm ebue}_{\Nis}(\Sm_{/X},\Spt)} \arrow[r, "L_X"]                   & \cD(X)                 
\end{tikzcd}$$
is left adjointable, i.e.,  the right-vertical functor admits a left adjoint $f_\sharp$, such that the induced Beck-Chevalley transformation $f_\sharp \circ L_S\rightarrow L_X\circ f_\sharp$ is an equivalence.
\item The operation $f_\sharp$ has base change formulae and projection formulae.
\item  The functor $S\mapsto\cD(S):\Sch^{\rm op}\rightarrow\cat$ is a sheaf in the Nisnevich topology.
\item $\{\sigma_{(S,\cL)}\}$ is a class of chosen equivalences of maps: for every $S\in\Sch$, and every line bundle $\cL$ on $S$, there are two maps 
$j,s_0:\mathbb{V}(\cL)\rightarrow \mathbb P(\cL\oplus\OO_S)$, where $j$ is the natural inclusion, and $s_0$ is the map to the $0$-section. $\sigma_{(S,\cL)}:j\stackrel{\simeq}\rightarrow s_0$ is an equivalence in $\cD(S)_{1_S/}$.
\item $\sigma_{(S,\cL)}$ is compatible with the base change and equivalences of line bundles.
\end{enumerate}
\end{defnprop}
\begin{proof}
  The $\infty$-category $\mathbf{PMotG}$ can be constructed directly. We first give the following constructions.
    \begin{itemize}
        \item 
We denote by $\mathbf{SHV}_\sharp$ the resulting $\infty$-category of $\cD$ satisfying the condition $(1)-(3)$, and we refer to it as the $\infty$-category of sheaf theories that admit $\sharp
$-operations.
\item 
For any $\cD\in\mathbf{SHV}_\sharp$, we have an anima $\Sigma_\cD$, whose objects are classes $\{\sigma_{(S,\cL)}\}$ satisfying the condition $(4)-(5)$.  Explicitly, this is the anima of commutative diagrams in the $\infty$-category of $\infty$-category-valued presheaves
$$
\begin{tikzcd}
(\bullet\rightrightarrows\bullet)\times B\mathbf G_m
  \arrow[r]
  \arrow[d, "{(j,s_0)}"']
&
(\bullet\rightarrow\bullet)\times B\mathbf G_m
  \arrow[d, "H"]
\\
\bigl(
S\mapsto
\mathbf{Shv}_{\rm Nis}^{\rm ebue}
(\Sm_{/S},\mathrm{Sp})_{\mathbf1_S/}
\bigr)
  \arrow[r, "L"]
&
\bigl(S\mapsto\cD(S)_{\mathbf1_S/}\bigr)
\end{tikzcd}
$$
Here, $H$ is the map that sends  
a line bundle to $\mathrm{ V}_S(\cL)\rightarrow\mathbb P_S(\cL\oplus\OO_S)$, and $L$ is the obvious one. Moreover, by the compatibility with the base changes and the equivalences of line bundles, the construction
$\cD\mapsto \Sigma_\cD$
also defines a functor 
$$\Sigma:\mathbf{SHV}_\sharp\rightarrow \ani.$$
\end{itemize}
By the constructions above, we can identify the $\infty$-category $\mathbf{PMotG}$ with the Grothendieck construction associated with the functor $\Sigma$, i.e., we define 
$$\mathbf{PMotG}:=\int_{\mathbf{SHV}_\sharp}\Sigma.$$
The only remaining issue is the presentability of the $\infty$-category $\mathbf{PMotG}_\cP$. We have the following observation:
\begin{enumerate}
    \item The $\mathbf{SHV}_\sharp$ is presentable. Indeed, the localization $$\Fun^{\rm acc}(\Sch^{\rm op},\alg(\prl^{\rm stab}))_{\shv^{\rm ebue}_{\Nis}(\cP_{/-},\Spt)/}\rightarrow\mathbf{SHV}_\sharp$$ is accessible.
    \item  The functor $\Sigma$ is corepresentable. To show this, we observe that the limits in $\mathbf{SHV}_\sharp$ are detected by the limits of the underlying functor of categories, which is computed point-wise. Then the limit-preserving property is obvious. It follows that there is a left adjoint $\gamma:\ani\rightarrow\mathbf{SHV}_\sharp$ to $\Sigma$, and an object $\PS:=\gamma(*)$, such that $\Sigma$ is representable by $\PS$, and the $\infty$-category $\mathbf{PMotG}$ is equivalent to the slice category $(\mathbf{SHV}_\sharp)_{\PS/}$.
\end{enumerate}
The proof is complete.
\end{proof}
\begin{defn}\label{premotivicgeometry}
We say that an object $\cD\in\mathbf{PMotG}$ is a \textit{pre-motivic geometry}. In particular, there is an initial pre-motivic geometry $\PS:S\mapsto\PS(S)$. 
\end{defn}
\begin{exmp}
We have the following examples of pre-motivic geometries:
\begin{enumerate}
    \item The effective logarithmic motivic theory $\llog\SH^{\rm eff}:S\mapsto\llog\SH^{\rm eff}(S)$. This is due to \cite[Theorem 3.3.7]{binda2025logarithmicmotivichomotopytheory}.
    \item The $\mathbb P^1$-stable logarithmic motivic theory $\llog\SH:S\mapsto\llog\SH(S)$.
    \item The theory of motivic spectra $\mathbf{MS}:S\mapsto \mathbf{MS}(S)$. This is due to \cite[Theorem 4.1]{AHI25}.
    \item The $\mathbb A^1$-motivic homotopy theory of Morel-Voevodsky-Khan $\SH:S\mapsto\SH(S)$.
\end{enumerate}
\end{exmp}
\begin{defn}\label{premotivicgeometryp1}
    We say that  a pre-motivic geometry $\cD$ is $\mathbb P^1$-stable if, for any $S\in\Sch$, the image of $\mathbb P^1_S/{\rm pt}:={\rm cofib}(\infty\rightarrow\mathbb P^1_S)$ is invertible in $\mathcal{D}(S)$. We denote by $\mathbf{PMotG}_{\mathbb P^1}$ the full subcategory of $\mathbf{PMotG}$ spanned by $\mathbb P^1$-stable pre-motivic geometries. Unwinding the definition, there is an initial $\mathbb P^1$-stable pre-motivic geometry $\msp:=\PS[(\mathbb P^1/{\rm pt})^{\otimes-1}]$.
\end{defn}
\begin{exmp}
We have natural maps of pre-motivic geometries 
$$\Phi:\msp\stackrel{L}\rightarrow\mathbf{MS}\stackrel{\iota}\rightarrow\llog\SH.$$
\end{exmp}
\begin{rmk}[$\mathbf{MS}=\llog\SH$]
It is conjectured that the map $\iota:\mathbf{MS}\rightarrow\llog\SH$ is an equivalence, c.f., \cite[Construction 4.0.19]{binda2025logarithmicmotivichomotopytheory}. Doosung Park gave an AI-assisted proof of this conjecture. See \cite{park2026motivicspectralogarithmic} for details.
\end{rmk}
\subsection{The universality of  $\mathbf{MS}$}
There is an initial $\mathbb P^1$-stable motivic theory $\msp$, and in particular, we have a unique classifying map $L:\msp\rightarrow \mathbf{MS}$. The definition of $\mathbf{MS}(S)$ for a derived scheme $S$ only involves inverting $\mathbb P^1$ in the $\infty$-category of ebue sheaves, and by \cite[Theorem 4.1]{AHI25}, there is a functorial  contraction of a line bundle in its projective completion. By definition, $\msp$ is obtained by inverting $\mathbb P^1$ in $\PS$. For any object $E\in\msp(S)$, and any line bundle $\cL$ lying over $S$,  there is a chosen null homotopy of the restriction map $E(\mathbb P_S(\cL\oplus \OO))\rightarrow E({\mathbb{V}_S(\cL)})$, which is compatible with pullback and equivalences of line bundles. The chosen null homotopy is not unique  a priori. In this subsection, we will show that the space of chosen null homotopies, which appears in the definition of $\msp$, is indeed contractible; therefore, the pre-motivic geometry $\msp$ is canonically equivalent to the theory of motivic spectra $\mathbf{MS}$.\\
Before proving the main result of this subsection, we should continue to understand Tang's axiom for motivic homotopy theory. In the proof of Definition-Proposition\autoref{sadxfdsXZgfvcxzfdczx}, the $\infty$-category $\mathbf{PMotG}$ is the Grothendieck construction of the functor $\Sigma:\mathbf{SHV}_\sharp\rightarrow\ani$. There is a left Kan fibration $$U:\mathbf{PMotG}\rightarrow\mathbf{SHV}_\sharp.$$
As the aim of this paper is to study the $\mathbb P^1$-stable motives, we restrict them to $\mathbb P^1$-stable objects. Let $\mathbf{SHV}_{\sharp,\Pone}$ be the subcategory of $\mathbf{SHV}_\sharp$ spanned by sheaf theories with $\sharp$-operations in which $\mathbb P^1/{\rm pt}$ is $\otimes$-invertible. We therefore obtain a left Kan fibration $$U_{\Pone}:\mathbf{PMot G}_{\mathbb P^1}\rightarrow \mathbf{SHV}_{\sharp,\Pone}.$$
The fiber of $U$ and $U_{\Pone}$ is computable. Let $\cD\in\mathbf{SHV}_\sharp$. For a derived scheme $S$, denote by $\map_S$ the mapping spectra in $\cD(S)$. Consider the following map
$${\rm res}:\lim_{(S,\cL)}\map_S(M(\mathbb{V}_S(\cL)),M(\mathbb P_S(\cL\oplus \OO)))\rightarrow\lim_{(S,\cL)}\map_S(1_S,M(\mathbb P_S(\cL\oplus \OO))).$$ Here $(S,\cL)$ runs over all pairs $(S,\cL)$, where $S$ is a derived scheme, and $\cL$ is a line bundle lying over $S$.
We denote by $\mathscr C_\cD$ the fiber of this map. Unwinding the definition, the fiber of $U_{\mathbb P^1}$ at $\cD$ is homotopic to the anima of paths $j\stackrel{\simeq}\rightarrow s_0$ in $\Omega^\infty \mathscr C_\cD$.
\begin{prop}\label{scxvbngfdszxdscxcvbgdfscxzcxxvgf}
    If $\cD$ is $\mathbb P^1$-stable, then the spectrum $\mathscr C_D$ is vanishing. As a consequence, the functor $U_{\mathbb P^1}$ is an equivalence.
\end{prop}
\begin{proof}
The $\infty$-category $\mathbf{SHV}_{\sharp,\mathbb P^1}$ admits an initial object $\mathbf{MS}$, the theory of motivic spectra. This is due to the universal property of $\mathbf{MS}$. For a $\cD\in\mathbf{SHV}_{\sharp,\Pone}$, there is a unique map $\mathbf{MS}\rightarrow \cD$. Using \cite[Theorem 4.1]{AHI25}, there is a canonical object in the fiber $U_{\Pone}^{-1}(\cD)$, which is functorial under maps in $\mathbf{SHV}_{\sharp,\Pone}$。 We will show that the map 
$${\rm res}:\lim_{(S,\cL)}\map_S(M(\mathbb{V}_S(\cL)),M(\mathbb P_S(\cL\oplus \OO)))\rightarrow\lim_{(S,\cL)}\map_S(1_S,M(\mathbb P_S(\cL\oplus \OO)))$$
is an equivalence.
Let $\map_S$ denote the mapping spectra in $\cD(S)$. Let $p:\mathbb{V}_S(\cL)\rightarrow S$ be the projection. The left hand term above $\map_S(M(\mathbb{V}_S(\cL)),M(\mathbb P_S(\cL\oplus \OO)))$ is equivalent to 
    $$\map_{\mathbb{V}_{S}(\cL)}(1_{\mathbb{V}_S(\cL)},p^*M(\mathbb P_S(\cL\oplus \OO)))\simeq \map_{\mathbb{V}_{S}(\cL)}(1_{\mathbb{V}_S(\cL)},M(\mathbb P_{\mathbb{V}_S(\cL)}(p^*\cL\oplus \OO))).$$ For a pair $(S,\cL)$, the pullback of $\cL$ along $\mathbb{ V}_S(\cL)\rightarrow S$ has the total space $$\mathbb{V}_S(\cL)\times_S\mathbb{ V}_S(\cL)\stackrel{\pi_2}\rightarrow \mathbb{V}_S(\cL).$$ Consider the tautological section $\delta$ induced by the diagonal map $$\mathbb{V}_S(\cL)\rightarrow \mathbb{V}_S(\cL)\times_S\mathbb{ V}_S(\cL).$$
    This induces a functor 
    $$\{(S,\cL)\}\rightarrow \{(S,\cL,s)\},(S,\cL)\mapsto (\mathbb{ V}_S(\cL),p^*\cL,\delta)$$
 from the $\infty$-category of pairs $(S,\cL)$ to the $\infty$-category of triples $(S,\cL,s)$, where $s$ is a section of $\cL$. By the definition of the tautological section $\delta$, the functor above is a right adjoint whose left adjoint is just the forgetful functor $(S,\cL,s)\mapsto (S,\cL)$. Therefore, it is cofinal.\\
 It turns out that we can compute the term
 $\lim_{(S,\cL)}\map_{\mathbb{V}_{S}(\cL)}(1_{\mathbb{V}_S(\cL)},M(\mathbb P_{\mathbb{V}_S(\cL)}(p^*\cL\oplus \OO)))$ as 
 $$\lim_{(S,\cL,s)}\map_S(1_S,M(\mathbb P_S(\cL\oplus\OO)))$$ and the map ${\rm res}$ is equivalent to the map 
 $${\rm res:}\lim_{(S,\cL,s)}\map_S(1_S,M(\mathbb P_S(\cL\oplus\OO)))\rightarrow \lim_{(S,\cL)}\map_S(1_S,M(\mathbb P_S(\cL\oplus\OO))),$$
 given by restricting along the $0$-section. We want to show that this map is an equivalence.\\
 Let $s$ be a section on $(S,\cL)$, and consider the triple $(\mathbb P^1_S,\cL(1),s')$, where $\cL(1):=p^*\cL\otimes\OO(1)$, and $s'$ is the section given by the product of $s$, with the section on $\OO(1)$ given by the coordinate. We have inclusions $i_1:(S,\cL,s)\rightarrow (\mathbb P^1_S,\cL(1),s')$ given by the section $1\in\mathbb P^1_S$, and $i_0:(S,\cL,0)\rightarrow (\mathbb P^1_S,\cL(1),s')$ given by the section $0\in\mathbb P^1_S$. We claim that there is a natural  equivalence of pullbacks
 $$i^*_0\simeq i_1^*: \map_{\mathbb P^1_S}(1_{\mathbb P^1_S},M(\mathbb P_{\mathbb P^1_S}(\cL(1)\oplus\OO)))\rightarrow \map_S(1_S,M(\mathbb P_S(\cL\oplus\OO))),$$
 which is functorial in $(S,\cL,s)$.\\
 Let us prove the claim. Using the normalization principle \cite[Theorem 3.10]{tang2026mathbfp1motivicgysinmap}, we can write the motives of projective bundles as 
 $$M(\mathbb P_S(\cL\oplus \OO))\simeq 1_S\oplus\Th_S(\cL), {\ } M(\mathbb P_{\mathbb P^1_S}(\cL(1)\oplus\OO))\simeq 1_{\mathbb P^1_S}\oplus \Th_{\mathbb P^1_S}(\cL(1)).$$
 For the direct summand of the unit $1_{\mathbb P^1_S}$, we have the equivalence of mapping spectra 
 $$\map_{\mathbb P^1_S}(1_{\mathbb P^1_S},1_{\mathbb P^1_S})\simeq \map_{S}(p_\sharp p^* 1_S, 1_S)\simeq \map_S(M(\mathbb P^1_S),S).$$
 The maps $i_0^*$ and $i_1^*$ are given by restricting a map $M(\mathbb P^1_S)\rightarrow 1_S$ along the $0$ and $1$ sections of $\mathbb P^1$, respectively. They are canonically equivalent to each other by \cite[Remark 2.7]{tang2026mathbfp1motivicgysinmap}.\\
 Now, we consider the Thom spaces. Consider the exact sequence of vector bundles on $\mathbb P^1_S$:
 $$0\rightarrow \OO(-1)\rightarrow \OO^{\oplus 2}\rightarrow \OO(1)\rightarrow 0.$$
 Tensoring with $p^*\cL$, and applying the symmetric monoidality of Thom spaces,\cite[Theorem 3.9]{tang2026mathbfp1motivicgysinmap}, we have canonical equivalences 
 $$\Th_{\mathbb P^1_S}(\cL(1))\simeq \Th_{\mathbb P^1_S}(\cL^{\oplus 2})\otimes \Th_{\mathbb P^1_S}(\cL(-1))^{\vee}.$$
 This gives rise to the following equivalences 
 \begin{align*}
 \map_{\mathbb P^1_S}(1_{\mathbb P^1_S},\Th_{\mathbb P^1_S}(\cL(1)))&\simeq  \map_{\mathbb P^1_S}(1_{\mathbb P^1_S},\Th_{\mathbb P^1_S}(\cL^{\oplus 2})\otimes \Th_{\mathbb P^1_S}(\cL(-1))^{\vee})\\
    &\simeq \map_{\mathbb P^1_S}(\Th_{\mathbb P^1_S}(\cL^{\oplus 2})^\vee\otimes \Th_{\mathbb P^1_S}(\cL(-1)),1_{\mathbb P^1_S})\\
    &\simeq\map_S(p_\sharp(\Th_{\mathbb P^1_S}(\cL^{\oplus 2})^\vee\otimes \Th_{\mathbb P^1_S}(\cL(-1))),1_S)\\
    &\simeq \map_S(p_\sharp\Th_{\mathbb P^1_S}(\cL(-1))\otimes \Th_S(\cL^{\oplus 2})^{\vee},1_S)
 \end{align*}
 where the last equivalence is given by the projection formula for the $\sharp$-operation. 
Moreover, we have the following equivalence 
$$p_\sharp\Th_{\mathbb P^1_S}(\cL(-1))\simeq\mathbb P_{\mathbb P^1}(\cL(-1)\oplus \OO)/\mathbb P_{\mathbb P^1}(\cL(-1)).$$
By basic algebraic geometry, we can write $\mathbb P_{\mathbb P^1}(\cL(-1)\oplus \OO)$ as a blow-up 
${\rm Bl}_S\mathbb P_S(\cL^{\oplus 2}\oplus \OO)$, and by the blow-up excision, we have that 
$$p_\sharp\Th_{\mathbb P^1_S}(\cL(-1))\otimes \Th_S(\cL^{\oplus 2})^{\vee}\simeq (\mathbb P_S(\cL^{\oplus 2}\oplus\OO)/1_S)\otimes \Th_S(\cL)^{\otimes-2}.$$
 Similarly, one can also write $ \map_S(1_S,\Th_S(\cL))$ as 
 $$\map_S(\Th_S(\cL)^\vee,1_S).$$
 The maps $i_0,i_1:\Th_S(\cL)^\vee\rightarrow (\mathbb P_S(\cL^{\oplus 2}\oplus\OO)/1_S)\otimes \Th_S(\cL)^{\otimes-2} $ correspond to the maps 
 $$\Th_S(\cL)\simeq \mathbb P(\cL\oplus\OO)/1_S\rightarrow \mathbb P_S(\cL^{\oplus 2}\oplus\OO)/1_S$$
 given by $\cL\oplus \OO\rightarrow \cL\oplus\cL\oplus\OO$ that send $(x,y)\mapsto (x,0,y)$ and $(x,y)\mapsto (0,x,y)$ respectively. The two sections are canonically homotopy equivalent to each other by  \cite[Corollary 4.9]{AHI25}.\\
 Now, we prove that ${\rm res}$ is an equivalence. For a triple $(S,\cL,s)$, we denote by $X_{(X,\cL,s)}$ the mapping spectrum $\map_S(1_S,M(\mathbb P(\cL\oplus \OO)))$ indexed by $(S,\cL,s)$, and we denote by $X_{(S,\cL)}$ the same mapping spectrum indexed by $(S,\cL)$. There is a functorial commutative diagram 
 $$\begin{tikzcd}
                                     & {X_{(\mathbb P^1_S,\cL(1),s')}} \arrow[ld, "i_1^*"'] \arrow[rd, "i_0^*"] &                 \\
{X_{(S,\cL,s)}} \arrow[rr, "\simeq"] &                                                                          & {X_{(S,\cL,0)}}
\end{tikzcd}$$
Let $W$ be a spectrum; a map $W\rightarrow \lim_{(S,\cL,s)}X_{(S,\cL,s)}$ corresponds to a diagram of maps $f_{(S,\cL,s)}:W\rightarrow X_{(S,\cL,s)}$, homotopically coherent with transition maps. The commutative diagram shows that this gives a canonical homotopy 
$$f_{(S,\cL,s)}\simeq i^*_1 f_{(\mathbb P^1_S,\cL(1),s')}\simeq i^*_0 f_{(\mathbb P^1_S,\cL(1),s')}\simeq f_{(S,\cL,0)}.$$
It follows that, post-composed with ${\rm res}$, the induced map ${\rm res}\circ f$ corresponds to a diagram of maps $f_{(S,\cL)}:W\rightarrow X_{(S,\cL)}$, where $f_{(S,\cL))}=f_{(S,\cL,s)}$. Conversely, for a map $g:W\rightarrow \lim_{(S,\cL)}X_{(S,\cL)}$, which corresponds to a diagram of maps $g_{(S,\cL)}:W\rightarrow X_{(S,\cL)}$, the universality of limits defines a diagram of maps $f_{(S,\cL,s)}:=f_{(S,\cL)}:W\rightarrow X_{(S,\cL,s)}$. This shows that the two spectra $\lim
_{(S,\cL,s)}X_{(S,\cL,s)}$ and $\lim
_{(S,\cL)}X_{(S,\cL)}$ are equivalent by the Yoneda lemma.\\
The proof is complete.
\end{proof}
\begin{rmk}
    The proposition above says that although the definition in the framework of Tang's motives requires chosen contraction of a line bundle in its projective closure, this chosen homotopy is redundant information, and all choices are canonically homotopic to the natural one given in \cite[Theorem 4.1]{AHI25}. 
\end{rmk}
\begin{thm}\label{sdfghfdsgcvzcxvbngcv}
    The map $L:\msp\rightarrow\mathbf{MS}$ is an equivalence.
\end{thm}
\begin{proof}
This is immediately obtained by Proposition\autoref{scxvbngfdszxdscxcvbgdfscxzcxxvgf}.
\end{proof}

\subsection{The symmetry of $\mathbb P^1$}\label{zxcvbgfdsujk}
By definition, the motivic category $\msp(S)$ is obtained by formally inverting $\mathbb P^1$ in Tang's universal motivic category $\PS(S)$. Equivalently, it is obtained by formally inverting $\mathbb P^1$ in $\shv_\Nis^{\rm ebue}(\Sm_{/S},\Spt)$. The operation of formal inversion of objects in symmetric monoidal $\infty$-categories is modeled by \textit{symmetric spectra}, which are very difficult to handle in general. In this subsection, we show that for defining motivic spectra starting from $\PS(S)$, the sequential spectra are enough. This will be used to construct the motive of Nygaard filtrations for prismatic cohomology in Construction\autoref{dsdvbgdzcvxdd}.
\begin{lem}\label{ghdsfxffgfrtesfcxbvcxz}
    The $3$-cycle $(123)$ action on $(\mathbb P^1/{\rm pt})^{\otimes 3}$ is homotopic to the identity in $\PS(S)$.
\end{lem}
\begin{proof}
We follow the argument in the proof of \cite[Proposition  3.2.16]{binda2025logarithmicmotivichomotopytheory}。
    For a short exact sequence of vector bundles over $X$,
    $$0\rightarrow \cF\rightarrow\cG\rightarrow\cE\rightarrow 0,$$
  Tang's splitting property for $\PS(S)$  \cite[Corollary 3.12]{tang2026mathbfp1motivicgysinmap} gives an equivalence 
  $$c:\Th_X(\cG)\stackrel{\simeq}\rightarrow\Th_X(\cF)\otimes\Th_X(\cE),$$
  which is natural under the equivalence of short exact sequences. In particular, if we have the following self-equivalence of the exact sequence:
  $$\begin{tikzcd}
0 \arrow[r] & \cF \arrow[r] \arrow[d, "{\rm id}"'] & \cG \arrow[r] \arrow[d, "f"'] & \cE \arrow[r] \arrow[d, "{\rm id}"] & 0 \\
0 \arrow[r] & \cF \arrow[r]                        & \cG \arrow[r]                 & \cE \arrow[r]                       & 0
\end{tikzcd}$$
we then have the following commutative diagram
$$\begin{tikzcd}
{\rm Th}_X(\cG) \arrow[d, "\Th(f)"'] \arrow[r, "c"] & \Th_X(\cF)\otimes\Th_X(\cE) \arrow[d, "{\rm id}"] \\
{\rm Th}_X(\cG) \arrow[r, "c"]                 & \Th_X(\cF)\otimes\Th_X(\cE)                      
\end{tikzcd}$$
All arrows above are equivalences. This shows that $\Th(f)$ is homotopic to the identity map.\\
Apply this to the following self-equivalence of exact sequences:
$$\begin{tikzcd}
0 \arrow[r] & \OO_X \arrow[r] \arrow[d, "{\rm id}"'] & \OO_X^{\oplus 2} \arrow[r] \arrow[d, "U_i"] & \OO_X \arrow[r] \arrow[d, "{\rm id}"] & 0 \\
0 \arrow[r] & \OO_X \arrow[r]                        & \OO_X^{\oplus 2} \arrow[r]                  & \OO_X \arrow[r]                       & 0
\end{tikzcd}$$
where $U_i$ is one of the maps given by matrices
$$U_1=\begin{pmatrix}
1 & 1 \\
0 & 1
\end{pmatrix},U_2=\begin{pmatrix}
1 & 0 \\
-1 & 1
\end{pmatrix}$$
It follows that $U_1$ and $U_2$ are homotopic to the identity map on $\Th_{X}(\OO_X^{\oplus 2})$. Therefore, the matrix 
$$B:=\begin{pmatrix}
0 & 1 \\
-1 & 0
\end{pmatrix}$$
is homotopic to the identity too, because $B=U_1U_2U_1$. Now, let us consider the $3$-cycle permutation on $\Th_X(\OO^{\oplus 3}_X)$, which corresponds to the following matrix 
$$C=\begin{pmatrix}
0 & 0 & 1\\
1 & 0 & 0\\
0 & 1 & 0\\
\end{pmatrix}=\begin{pmatrix}
0 & -1 & 0\\
1 & 0 & 0\\
0 & 0 & 1\\
\end{pmatrix}\begin{pmatrix}
1 & 0 & 0\\
0 & 0 & -1\\
0 & 1 & 0\\
\end{pmatrix}=(B^{-1}\oplus{\rm id})({\rm id}\oplus B^{-1}).$$
It turns out that $C$ acts trivially on $\Th_X(\OO^{\oplus 3}_X)$. Let $X=S$.  The permutation of $(\mathbb P^1/{\rm pt})^{\otimes 3}$ is homotopic to $C$ acting on $\Th_S(\OO_S^{\oplus 3})$, which should be trivial. Then the result follows. 
\end{proof}
Let $\CC^\otimes$ be a symmetric monoidal presentable stable $\infty$-category, let $P\in\CC:=\CC^\otimes_{\langle1\rangle}$ be an object in the underlying $\infty$-category, and let $\Omega_P:\CC\rightarrow\CC$ be the functor $X\mapsto \underline{\map}_\CC(P,X)$.
We denote by $\Spt_P^{\rm seq}(\CC)$ the following limit 
$$\Spt_P^{\rm seq}(\CC):=\lim(......\rightarrow\CC\stackrel{\Omega_P}\rightarrow\CC\stackrel{\Omega_P}\rightarrow \CC\stackrel{\Omega_P}\rightarrow......)$$
We refer to it as the $\infty$-category of \textit{sequential $P$-spectra} in $\CC$. There is a natural functor
$$\Theta:\CC[P^{\otimes -1}]\rightarrow \Spt_P^{\rm seq}(\CC).$$
If the cyclic permutation on $P^{\otimes3}$ is homotopic to the identity, the functor $\Theta$ is an equivalence, and therefore the target admits a unique symmetric monoidal structure such that $\Theta$ is symmetric monoidal. We refer to \cite[Theorem 2.26]{Robalo2015} for details.
We have the following direct corollary.
\begin{cor}\label{dfgcxfdzsdsxz}
    The forgetful functor $\msp(S)\rightarrow\Spt^{\rm seq}_{(\mathbb P^1/{\rm pt})}\PS(S)$ is an equivalence.
\end{cor}
\subsection{Compact generation}
\begin{prop}\label{fgbfndmxgfd}
   Fix a derived scheme $S$. The $\infty$-category $\PS_(S)$ is compactly generated, and the
   right-adjoint $R: \PS(S)\rightarrow \shv_\Nis^{\rm ebue}(\Sm_{/S},\Spt)$ of the
   natural functor $L:\shv_\Nis^{\rm ebue}(\Sm_{/S},\Spt)\rightarrow \PS(S)$ is colimit-preserving and conservative.
   In particular, the adjoint pair $(L,R)$ is monadic.    The shifts of  images of objects in $\Sm_{/S}$ form a class of compact generators of $\PS(S)$.
\end{prop}
\begin{proof}
 For a derived scheme $S$, let $\PS'(S)$ be the inductive completion of the thick subcategory of $\PS(S)$ generated by $M(X)$, where $X$ runs over $\Sm_{/S}$. The assignment $S\mapsto \PS'(S)$ defines a  pre-motivic geometry $\PS'\in\mathbf{PMotG}$, and there is a map $f:\PS'\rightarrow\PS$, induced by the functor $\PS'(S)\rightarrow\PS(S)$. On the other hand, as $\PS$ is universal, there is a unique map $\PS\rightarrow\PS'$ induced by taking the left Kan extension of the functor $\Sm_{/S}\rightarrow\PS'(S)$ along the functor $\Sm_{/S}\rightarrow\PS(S)$. It follows that the composition $\PS(S)\rightarrow\PS'(S)\rightarrow\PS(S)$ is homotopic to the identity, and the composition $\PS'(S)\rightarrow\PS(S)\rightarrow\PS'(S)$ is also homotopic to the identity. Therefore, we have that $\PS\simeq\PS'$. The colimit-preserving
 property of the right adjoint is guaranteed by the compact generation of representable motives $M(X)$ in $\PS(S)$.
\end{proof}
\begin{rmk}\label{sdzfxghfasaZesdzcxgfvcxz}
The functors $\PS,\msp:\sch^{\rm op}\rightarrow\prl$ send filtered limits of derived schemes to filtered colimits in $\prl$ (instead of $\cat$).
\end{rmk}

\section{Motivic six-functor formalisms}
In this section, we will review the basic notion of six-functor formalisms, which is a common framework for cohomology theories in mathematics. We will apply the general six-functor formalism to motivic homotopy theory.
\subsection{Basic settings}
We will follow Scholze's work on the unified framework of six-functor formalisms proposed in \cite{scholze2025six}.\\
Let $\CC$ be a symmetric monoidal $\infty$-category, whose symmetric monoidal structure is given by the Cartesian product, and $E$ be a set of maps in $\CC$, which is stable under composition and pullbacks along any maps in $\cC$. We have a symmetric monoidal $\infty$-category $\corr(\cC,E)$, whose objects are the same as those in $\CC$, while a map from $X$ to $Y$ is a diagram 
$$X\stackrel{f}\leftarrow T\stackrel{g}\rightarrow Y$$
in $\cC$, such that $T\rightarrow Y$ lies in $E$. We leave the definition of the $\infty$-category structure of $\corr(\CC,E)$ for readers in Gaitsgory's paper \cite[5.1.1 and 5.1.2]{Gaitsgory2013IndCoh}, using
\textit{complete Segal spaces
}, in Liu-Zheng's paper \cite[Definition 6.1.1 and Lemma 6.1.2]{LiuZheng2017SixOperations}, which employs an explicit simplicial set construction, and in Mann's paper \cite[Definition A.5.2 and Definition A.5.4]{Mann2022SixFunctors} for a more readable, streamlined, and simplified version. The symmetric monoidal structure of $\corr(\cC,E)$ is studied in \cite[Lecture III]{scholze2025six}.\\
Nevertheless, we have a symmetric monoidal category $\corr(\cC,E)^\otimes$, whose symmetric monoidal product coincides with that in $\cC$ at the level of $0$-cells. A \textit{three-functor formalism} is a lax symmetric monoidal functor 
$$\cD:\corr(\cC,E)\rightarrow \cat.$$
For a map $$X\stackrel{f}\leftarrow T\stackrel{g}\rightarrow Y\simeq (T\stackrel{{\rm id}}\leftarrow T\stackrel{g}\rightarrow Y)\circ(X\stackrel{f}\leftarrow T\stackrel{{\rm id}}\rightarrow T),$$
 we write the image of it under $\cD$ as $g_!f^*$. In particular, the functor $\cD$ encodes a unique symmetric monoidal structure on $\cD(X)$ for any $X\in \CC$, because any $X$ in $\corr(\cC,E)$ is an algebra object via the diagonal map.\\
 A \textit{six-functor formalism} is a three functor formalism such that for any $X\stackrel{f}\leftarrow T\stackrel{g}\rightarrow Y$, the functors $f^*$ and $g_!$ admit right adjoints, and the symmetric monoidal structure on $\cD(X)$ is closed for any $X\in\cC$. In this case, we denote by $f_*$, $g^!$, and $\underline{\map}(\cF,-)$ those right adjoints, 
respectively.\\
All six-functor formalisms used in this work are presentable and stable .
For simplicity, we will replace the target $\cat$ of a six-functor formalism with $\prl^{\rm stab}$. Therefore, under this assumption, we will say that a six-functor formalism is a symmetric monoidal functor 
$$\cD:\corr(\CC,E)\rightarrow\prl^{\rm stab}.$$
\subsection{Recollection of construction of six-functor formalisms}
In this section, we will recall a general approach for constructing six-functor formalisms from explicit geometric recipes. This is an abstraction of the same  method for
the 
construction of six-functor formalisms in many distinct areas of mathematics, such as Kashiwara's six-functor formalism for sheaves in topological spaces \cite{MR1299726},  Ayoub's six-functor formalism for $\mathbb A^1$-motives \cite{ayoub2006these}, and Clausen-Scholze's six-functor formalism for quasi-coherent sheaves on analytic stacks \cite{ClausenScholze2024AnalyticStacks}.\\
We will use the following specific type of  $\infty$-category of correspondences $\corr(\cC,E)$, which is given by the following ingredients:
\begin{enumerate}
    \item There is a subset $I\subseteq E$, which is stable under pullbacks and compositions.
    \item There is a subset $P\subseteq E$, which is stable under pullbacks and compositions.
    \item  If a map $f\in I\cap P$, then $f$ is $n$-truncated for some $+\infty>n\geq-2$.
    \item For any map $f\in E$, there is a map $j\in I$, and a map $\overline{f}\in P$, such that $f\simeq \overline{f}\circ j$.
\end{enumerate}
If the classes $I,P$ are fixed, we will denote by $\corr(\CC,E,I,P)$ the $\corr(\CC,E)$ together with the specific classes $I$ and $P$.
In practice, many useful correspondences that arise in geometry and arithmetic satisfy this form: the class $I$ should be thought of as the class of open immersions, and the class $P$ should be thought of as the class of proper maps. 
\begin{exmp}
We have the following examples of $\corr(\cC,E,I,P)$:
\begin{enumerate}\label{nsjewssnxcbdxcbxcbdhsjzm}
    \item $\CC$ is the $1$-category of locally compact Hausdorff spaces. $I$ is the class of open immersions, and $P$ is the class of proper maps. Here, a map $f:X\rightarrow Y$ of topological spaces is called proper if for any compact subspace $K$ in $Y$, the pullback $f^{-1}(K)$ is compact in $X$;
    \item $\CC=\sch$ is the $\infty$-category of  derived schemes. $I$ is the class of open immersions, and $P$ is the class of proper maps.
\item $\CC=\sch$ is the $\infty$-category of  derived schemes. $I$ is the class of open immersions, and $P$ is the class of projective maps.
\end{enumerate}
\end{exmp}
In this paper, we will use the following result on the existence  of the six-functor formalisms that are compatible with the chosen classes $I$ and $P$, due to Liu-Zheng \cite{LiuZheng2017SixOperations}, Mann \cite{Mann2022SixFunctors} and Scholze \cite{scholze2025six}.
\begin{thm}\cite[Theorem 4.6]{scholze2025six}\label{xmndfjsksmxnncbndhs}
Let $\corr(\cC,E,I,P)$ be as above. Fix  a lax symmetric monoidal functor $\cD^*:\CC^{\rm op}\rightarrow \prl^{\rm stab}$, and denote by $f^*$ the image $\cD^*(f)$ of $f$ under $\cD^*$.
Assume that it satisfies the following conditions:
\begin{enumerate}
    \item For any $j\in I$, the functor $j^*$ admits a left adjoint $j_!$, and $j_!$ satisfies base change formulae and projection formulae.
    \item For any $p\in P$, the functor $p^*$ admits a right  adjoint $p_*$, and $p_*$ satisfies base change formulae and projection formulae.
    \item  Maps in $I$ and $P$  satisfy the following compatibility condition: for a pullback square
    $$\begin{tikzcd}
U' \arrow[r, "j'"] \arrow[d, "p'"'] & S' \arrow[d, "p"] \\
U \arrow[r, "j"]                    & S                
\end{tikzcd}$$
such that $j,j'\in I$ and $p,p'\in P$, the natural exchange transformation
$$j_!p'_*\rightarrow p_*j'_!$$
is an equivalence.
\end{enumerate}
Then there is a canonical six-functor formalism $$\cD^*_!:\corr(\cC,E)\rightarrow\prl^{\rm stab},$$
such that:
\begin{enumerate}
    \item The restriction of $\cD^*_!$ along the embedding $\CC^{\rm op}\subset \corr(\cC,E), X\mapsto X$ is equivalent to $\cD^*$.
    \item For any $f:X\rightarrow Y$ in $E$, such that there is a decomposition $f:X\stackrel{j}\rightarrow \overline X\stackrel{\overline{f}}\rightarrow Y$, where $j\in I$ and $\overline f\in P$, there is a functorial equivalence $f_!\simeq \overline{f}_*j_!$.
\end{enumerate}
\end{thm}
\begin{rmk}[Uniqueness of six-functor formalisms]
We can interpret the uniqueness of six-functor formalisms in the following way: let $\mathbf{6FF}(\cC,E):=\Fun^{\rm Lax}(\corr(\cC,E),\prl^{\rm stab})$ be the $\infty$-category of six-functor formalisms with source $\corr(\CC,E)$, and we let
$\mathbf{6FF}(\CC,E,I,P)$ be the full subcategory of $\mathbf{6FF}(\cC,E)$ spanned by six-functor formalisms that satisfy the condition $(1)-(3)$ of Theorem\autoref{xmndfjsksmxnncbndhs}. If we further assume that all maps in $E$ are truncated, then the forgetful functor 
$$\mathbf{6FF}(\CC,E,I,P)\rightarrow \Fun^{\rm Lax}(\cC^{\rm op},\prl^{\rm stab})$$
induces an equivalence to the non-full subcategory of the target consisting of functors satisfying the conditions $(1)-(3)$ of Theorem\autoref{xmndfjsksmxnncbndhs}, and of maps that preserve base change formulae and projection formulae in $I$ and $P$ respectively. This is the main theorem of the uniqueness of six-functor formalisms of Dauser-Kuijper \cite[Theorem 1.3]{dauser2025uniquenesssixfunctorformalisms}.\\
Unfortunately, this uniqueness theorem is not very suitable in this paper, as in derived algebraic geometry, a proper map is usually not truncated. 
\end{rmk}
A six-functor formalism on a correspondence $\corr(\cC,E)$ also has a unique extension to the category of stacks on $\cC$, under some conditions. We have the following result.
\begin{thm}\cite[Proposition 5.16]{scholze2025six}\label{xzmnsajhbxs}
Let $\tau$ be a sub-canonical Grothendieck topology on $\cC$.  Let $\cD:\corr(\cC,E)\rightarrow\alg(\prl^{\rm stab})$  be a six-functor formalism. Assume that  any $\tau$-cover in $\CC$ has universal $!$-descent. Then there is a unique six-functor formalism
$$\widetilde{\cD}:\corr(\shv_\tau(\CC),\widetilde{E})\rightarrow \alg(\prl^{\rm stab})$$
such that the restriction along $\cC^{\rm op}\subset \corr(\shv_\tau(\cC),\widetilde{E})$ is the image of $\cD^*$ under the equivalence $\shv_\tau(\cC,\prl^{\rm stab})\simeq \shv_\tau(\shv_\tau(\cC),\prl^{\rm stab})$.\\ 
As a consequence,  all six-functor formalisms defined on $\sch$ whose $!$-able maps are given by $(2)$  and $(3)$ of Example\autoref{nsjewssnxcbdxcbxcbdhsjzm}, and satisfy the condition above, admit a unique extension to $(\sch,E_{\rm clft})$. Here, $E_{\rm clft}$ is the class of classically locally finite type maps.

\end{thm}
\subsection{A framework for motivic six-functor formalisms}
Recall that we have defined the notion of pre-motivic geometries, see Definition\autoref{premotivicgeometry} and \autoref{premotivicgeometryp1}. Fix a $\mathbb P^1$-stable pre-motivic geometry $\cD$. We let the Thom space construction $\Th$ in $\cD$ be the one induced by the classifying map $\PS\rightarrow \cD$ from Tang's universal pre-motivic geometry.
Let $\cE\in{\rm K}_0(S)$ be a virtual vector bundle over a derived scheme $S$. We let $\Sigma^\cE:\cD(S)\rightarrow\cD(S)$ be the functor sending $X$ to $X\otimes\Th(\cE)$. 
\begin{defn}
    A \textit{motivic geometry} is a $\mathbb P^1$-stable pre-motivic geometry $\cD\in\mathbf{PMotG}_{\mathbb P^1}$, such that
    \begin{enumerate}
        \item 
    for any closed immersion $i:Z\rightarrow S$, the right adjoint $i_*:\cD(Z)\rightarrow\cD(S)$ of $i^*$ is colimit-preserving and has base change formulae and projection formulae;
    \item For a smooth projective map $f:X\rightarrow S$,   there is a natural equivalence 
    $f_\sharp\Sigma^{-\Omega_{X/S}}\stackrel{\simeq}\rightarrow f_*:\cD(X)\rightarrow \cD(S)$.
       \end{enumerate}
    A map $f:\cD\rightarrow \cE$ of motivic geometries is a map of $\mathbb P^1$-stable pre-motivic geometries such that for any closed immersion $i:Z\rightarrow S$, the following commutative diagram
    $$\begin{tikzcd}
\cD(S) \arrow[d, "i^*"'] \arrow[r, "f_S"] & \cE(S) \arrow[d, "i^*"] \\
\cD(Z) \arrow[r, "f_Z"]                   & \cE(Z)                 
\end{tikzcd}$$
is right adjointable for the vertical arrows, i.e., the map $f$ is compatible with $i_*$.\\
We let the \textit{$\infty$-category of motivic geometries} $\mathbf{MotG}$ be the non-full subcategory of $\mathbf{PMotG}_{\mathbb P^1}$ spanned by motivic geometries and maps of motivic geometries.
\end{defn}
One can see that any motivic geometry $\cD\in\mathbf{MotG}$ canonically defines a six-functor formalism on $\corr(\sch,E_{\rm clft })$, such that
\begin{enumerate}
    \item 
for an open immersion $j:U\rightarrow S$, we have that $j^!\simeq j^*$, and
\item for a projective map $f:X\rightarrow S$, we have that $f_!\simeq f_*$.
 \end{enumerate}   
This is a direct corollary of Theorem\autoref{xmndfjsksmxnncbndhs} and Theorem\autoref{xzmnsajhbxs}. We 
denote by $\cD^*_!$ the resulting six-functor formalism associated with $\cD$.
Moreover, we also have the following result.
\begin{prop}\label{rfgvfghjazlfchn}
    The assignment $\cD\mapsto \cD^*_!$ induces a functor 
    $$(-)^*_!:\mathbf{MotG}\rightarrow\mathbf{6FF}(\Sch,E_{\rm clft}).$$
\end{prop}
\begin{proof}
    This is a direct corollary of Theorem\autoref{xmndfjsksmxnncbndhs} and   
    Theorem\autoref{xzmnsajhbxs}.
\end{proof}
\begin{defn}
    A \textit{motivic six-functor formalism} on $\corr(\sch,E_{\rm clft})$ is a six-functor formalism lying in the essential image of the functor $(-)^*_!$
\end{defn}
The uniqueness theorem of the six-functor formalism of Dauser-Kuiper states that for a quadruple $(\cC,E,I,P)$, if the maps in $P$ are truncated, a class of data listed in Theorem\autoref{xmndfjsksmxnncbndhs}  determines a unique six-functor formalism on $\corr(\cC,E)$, such that $j^!\simeq j^*$  for $j\in I$, and $p_!\simeq p_*$ for $p\in P$. If the maps in $\cC$ are not truncated, there exists a counterexample for the uniqueness of the six-functor formalisms; see \cite[Section 4]{dauser2025uniquenesssixfunctorformalisms}. Therefore, this theorem  cannot be directly applied to determine the uniqueness of the  six-functor formalism associated with given data for $(\sch,E_{\rm clft},I,P)$, as a proper map $f:X\rightarrow S$ of derived schemes is not truncated in general. We have the following conjecture.
\begin{conj}
 The fucntor $(-)_!^*:\mathbf{MotG}\rightarrow\mathbf{6FF}(\Sch,E_{\mathrm{clft}})$ is fully faithful.    
\end{conj}

The following is the main result of this paper.
\begin{thm}\label{existenceof6ff}
 The pre-motivic geometry $\msp$ lies in $\mathbf{MotG}$. As a consequence, 
    there is a  six-functor formalism  $$\msp^*_!:\corr(\sch,E_{\rm clft})\rightarrow\alg(\prl^{\rm stab}),$$
   which satisfies the conditions listed in Proposition\autoref{xmndfjsksmxnncbndhs}.
\end{thm}
We will prove this theorem in \autoref{rfgcdfghvbjnbfgbcv}.

\section{Existence  of motivic six-functor formalism}\label{sabbhnmhgvbnjhjgvbnjkjh}
In this section, we will show the existence  of the motivic six-functor formalism for the
 $\mathbb P^1$-stable pre-motivic geometry $\msp$.
\subsection{Ambidexterity for projective maps \`a la Annala-Hoyois-Iwasa}
In this subsection, we review the ambidexterity theorem of Annala-Hoyois-Iwasa \cite[Theorem 5.9]{annala2024atiyahdualitymotivicspectra}, which states that projective spaces are cohomologically smooth, dualizable, and have a specific form of dualizing complexes given by the Thom spaces of cotangent bundles.\\
Fix a $\mathbb P^1$-stable pre-motivic geometry $\cD$, and assume that for any $S\in\sch$, $\cD(S)$ is generated by the image of the functor $\Sm_{/S}\rightarrow \cD(S),(f:X\rightarrow S)\mapsto f_\sharp 1_X$
under taking suspensions, Tate twists, and colimits.
\begin{thm}\cite[Theorem 5.9]{annala2024atiyahdualitymotivicspectra}\label{zxcmdsanjsmzwszgfds}
    Let $f:X\rightarrow S$ be a smooth  projective map. There is a natural equivalence 
    $$f_\sharp\Sigma^{-{ \Omega}_{X/S}}\simeq f_*.$$
    Here, $\Omega_{X/S}$ is the relative cotangent bundle of $f$.
\end{thm}
We sketch the proof here and refer the reader to
\cite{annala2024atiyahdualitymotivicspectra} for details.
Recall that, for the  $\mathbb P^1$-stable pre-motivic geometry $\cD$, we have the following inputs:
\begin{enumerate}
\item The functor $\cD^*$ has Nisnevich descent.
    \item For a smooth map $f:X\rightarrow S$, the pullback $f^*$ has a left adjoint $f_\sharp$, which has base change and the projection formula. There is blow-up excision.
    \item Tang’s $\mathbb P^1$-Gysin maps, which are functorial in excessive maps, have $2$-fold compositions of closed immersions and normalization principles, c.f., \cite[Section 2 and 3]{tang2026mathbfp1motivicgysinmap}.
\end{enumerate}
We then sketch the proof of the ambidexterity theorem. It is given by the following ingredients:
\begin{enumerate}
    \item Construct the evaluation map and the comparison map, \cite[Construction 3.1]{annala2024atiyahdualitymotivicspectra}. 
    Let $f:X\rightarrow S$ be a smooth map.
    The diagonal map $\delta:X\rightarrow X\times_SX$ will define a natural bilinear pair in $\cD(S)$:
    $${\rm ev:}\Th_X(\cE)\otimes\Th_X (-\cE- {\Omega}_{X/S})\simeq \Th_{X\times_SX}(\cE\boxplus (-\cE- {\Omega}_{X/S}))\rightarrow\Th_X(\cN_\delta- {\Omega }_{X/S})\simeq f_\sharp 1_X\rightarrow 1_S.$$
    Here, the first equivalence is given by the symmetric monoidality of Thom spaces, the second map is given by the  Gysin map, and the third equivalence is given by the natural equivalence $\cN_\delta\simeq\Omega_{X/S}$.
    The evaluation map satisfies a swap symmetry, with an
invertible sign correction, see \cite[Proposition 3.8]{annala2024atiyahdualitymotivicspectra}.
\item A null-sequence for induction. Let $Z$ and $Y$ be smooth subschemes in $X$ over $S$, which are disjoint. Then there is a null-sequence
$$\Th_Y(\cE|_Y)\stackrel{{\rm inc}}\rightarrow \Th_X(\cE)\stackrel{\rm gys}\rightarrow \Th_Z(\cE|_Z\oplus\cN_{Z/X}).$$
Here, the first map is the natural inclusion, and the second one is given by the Gysin map. This construction is compatible with the dual, i.e., we have the following commutative diagram
$$\begin{tikzcd}
\operatorname{Th}^{\vee}_Z
  \bigl(\xi|_Z \oplus \Omega_X|_Z\bigr)
  \arrow[r, "\operatorname{inc}"]
  \arrow[d]
&
\operatorname{Th}^{\vee}_X
  \bigl(\xi \oplus \Omega_X\bigr)
  \arrow[r, "\operatorname{gys}"]
  \arrow[d]
&
\operatorname{Th}^{\vee}_Y
  \bigl(\xi|_Y \oplus \Omega_Y\bigr)
  \arrow[d]
\\
\operatorname{Th}_Z
  \bigl(\xi|_Z \oplus \cN_Z\bigr)^{\vee}
  \arrow[r, "\operatorname{gys}^{\vee}"']
&
\operatorname{Th}_X(\xi)^{\vee}
  \arrow[r, "\operatorname{inc}^{\vee}"']
&
\operatorname{Th}_Y(\xi|_Y)^{\vee}.
\end{tikzcd}$$
The proof of the commutativity is given in \cite[Proposition 3.4]{annala2024atiyahdualitymotivicspectra}.
\item Induction for projective spaces. Let $X=\mathbb P_S^n$, $Z=\mathbb P_S^{n-1}$ and $Y=\mathbb P_S^0$, and let $\cE\simeq\OO(-1)^{\oplus m}$, for some $n,m\in\N$. The above sequence is exact, see \cite[Corollary 4.5]{annala2024atiyahdualitymotivicspectra}. Then, applying  the induction, we can show that for $X=\mathbb P^n_S$, and $\cE\simeq\OO(-1)^{\oplus m}$, the evaluation pairing
${\rm ev}:\Th_{\mathbb P^n_S}(\cE)\otimes\Th_{\mathbb P^n_S}(-\cE-\Omega_{\mathbb P^n_S})\rightarrow 1_S$
is perfect \cite[Theorem 4.6]{annala2024atiyahdualitymotivicspectra}.
\item Ambidexterity. Let $f: X\rightarrow S$ be a smooth projective map, and let $f_!:=f_\sharp\Sigma^{-{\Omega}_{X/S}}$. Show that $f_!$ is a right adjoint of $f^*$. This is given in \cite[Proposition 5.7]{annala2024atiyahdualitymotivicspectra}.
\end{enumerate}
\subsection{Base change formula I: reducing to a special case}
Let $f:X\rightarrow S$ be a projective map of derived schemes, and $g:S'\rightarrow S$
 be another map. Form a pullback square
 $$\begin{tikzcd}
X' \arrow[d, "g'"'] \arrow[r, "f'"] & S' \arrow[d, "g"] \\
X \arrow[r, "f"]                    & S                
\end{tikzcd}$$
We have the following base change natural transformation 
$${\rm BC}:g^*f_*\rightarrow f'_*g'^*:\msp(X)\rightarrow \msp(S').$$ 
 The $\mathbb A^1$-motivic version of the base change equivalence is already given in Ayoub's thesis \cite[Corollaire 1.7.18]{ayoub2006these}, and it has been generalized to proper maps by Cisinski-D\'eglise in \cite[Theorem 2.4.50]{Cisinski_2019}. Khan proved that the same equivalence also holds for the motivic homotopy theory of derived schemes \cite[Section 7.5]{Khan2016}. In Park's $\mathbb A^1$-invariant log motivic theory, the base change equivalence is also true, see \cite{park2026motivicsixfunctorformalismlog} for details. All the proofs of projective base change equivalence depend on the localization theorem of  Morel-Voevodsky, c.f., \cite[Theorem 3.2.21]{MV99}, while this is not true for the non-$\mathbb A^1$-motives. We will provide a proof of base change equivalence for projective maps without the assumption of the localization principle. We point out that, together with the (weak) cohomological properness for proper maps  Proposition\autoref{sdfghdfsazxcsddfxcvrsdfzxsdf}, the projective base change equivalence can be immediately generalized to proper maps.\\
 We intend to prove in the following three subsections that the base change transformation  is an equivalence. In this subsection, we reduce the proof of base change to a special case.
 \begin{defn}
  Let $\prl^\omega$ be  the $\infty$-category of compactly generated presentable $\infty$-categories, whose maps are compact-preserving left adjoints.\\
 A \textit{finitary coefficient theory} is a filtered colimit-preserving functor 
  $\cC:\Sch^{\rm op}\rightarrow \prl^\omega$, such that it is a sheaf in the Nisnevich topology.\\
  Consider the following pullback square,
  $$\begin{tikzcd}
X' \arrow[r, "g'"] \arrow[d, "f'"'] & X \arrow[d, "f"] \\
S' \arrow[r, "g"]                   & S               
\end{tikzcd}$$
 We say that $f$ has  \textit{base change along $g:S'\rightarrow S$} if the natural transformation $g^*f_*\rightarrow f'_*g'^*: \CC(X)\rightarrow \CC(S')$ induced by adjunction is an equivalence. \\
We say that $f:X\rightarrow S$ \textit{has base change} if it has base change along any maps  $S'\rightarrow S$.\\
We say that $f:X\rightarrow S$ \textit{has universal base change} if for any map $S'\rightarrow S$, the projection  $S'\times_SX\rightarrow S'$ has base change.
\end{defn}

The following is the main result of this subsection.
\begin{prop}\label{sdnmbgfjnbvghbnbhjnj}
Let $\CC:\Sch^{\rm op}\rightarrow \prl^\omega$
be a finitary coefficient theory. Then the following assertions are equivalent:
\begin{enumerate}
    \item Projective maps have universal base change;
    \item Projective maps have  base change;
    \item Smooth projective maps and  closed immersions have base change;
    \item Relative projective spaces $\mathbb P^n_S\rightarrow S$ have universal base change, and the following is true: if a projective map $f:X\rightarrow S$ has universal base change, and $i:S\rightarrow X$ is a section of $f$, then $i$ has universal base change. 
\end{enumerate}
 \end{prop}
\begin{proof}
The implications $(1)\Rightarrow(2)\Rightarrow(3)$, $(2)\Rightarrow (1)$, and $(3)\Rightarrow (2)$ are trivial. It is obvious that $(1)\Rightarrow (4)$.\\
It remains to show that $(4)\Rightarrow(3)$. It is enough to show that closed immersion has universal base change.
Let $S$ be a derived scheme, and consider the projection $\pi:\mathbb P^1_S\rightarrow S$. By assumption, the zero section $0_S:S\rightarrow\mathbb P^1_S$ has universal base change. Pulling back along $\mathbb A^1_S\subset\mathbb P^1_S$, the zero section $0_S:S\rightarrow\mathbb A^1_S$ also has universal base change. 
As $\CC$ is a sheaf in the Nisnevich topology, without loss of generality, we assume that $S=\spec R$ is affine. Put 
 $$Y^n_R:=\spec\sym_R^\bullet R[n],$$
 the free animated $R$-algebra with homotopy degree $n$. In particular, one has $Y^0_R\simeq\mathbb A^1_R$, and 
 $$Y^{n+1}_R\simeq \spec R\times_{Y_R^n}\spec R.$$
 For $n=0$, we already know that the zero section $0_R:\spec R\rightarrow Y^0_R$ has universal base change by assumption.
 We proceed by induction.
 Suppose that the $n$-th zero section $0_R^n:\spec R\rightarrow Y^n_R$ has universal base change. Form the following pullback square
 $$\begin{tikzcd}
Y^{n+1}_R \arrow[d] \arrow[r] & \spec R \arrow[d, "0_R^n"] \\
\spec R \arrow[r, "0^n_R"]    & Y^n_R                     
\end{tikzcd}$$
The universality of $0_R^n$ implies that the projection $Y_R^{n+1}\rightarrow \spec R$ has universal base change. Observe that the $(n+1)$-th zero section $0_R^{n+1}:\spec R\rightarrow Y_R^{n+1}$ is a section of the projection. It follows that $0_R^{n+1}$ also has universal base change. Applying induction, we know that all $0_R^n$ have  universal base change for all $n\in\N$.\\
Let $i:Z\rightarrow S$ be a finitely presented closed immersion. By Zariski descent, the base change equivalence can be detected Zariski locally. After a Zariski localization on the target, we can find a sequence of closed immersions 
$$Z=Z_0\rightarrow Z_1\rightarrow Z_2\rightarrow......\rightarrow Z_n=S,$$
such that each $Z_i\rightarrow Z_{i+1}$ is equivalent to a base change of a higher zero section. It follows that every map in the above sequence has universal base change. Then so does the composition $i:Z\rightarrow S$, by the compatibility of Beck-Chevalley transformations formed in \cite[Appendix
C]{CLL24}.\\
Finally, assume that $i:Z\rightarrow S$ is an arbitrary closed immersion. By Zariski descent, we can work with the case that $S\simeq \spec R$  and $Z=\spec A$ are affine. Write the map $R\rightarrow A$ as a filtered colimit $A=\varinjlim{A_\lambda}$, where $A_\lambda$ are finitely presented closed immersions into $R$, and the transition maps $A_\lambda\rightarrow A_\mu$ are also finitely presented closed immersions. In the category of derived schemes, we have that $Z=\varprojlim Z_\lambda$, where for an index $\lambda$, $Z_\lambda=\spec A_\lambda$. Denote by $i_\lambda:Z_\lambda\rightarrow S$ the corresponding closed immersion. For a compact object $E\in\CC(Z)\simeq \varinjlim^{\prl^\omega}_\lambda\CC(Z_\lambda)$, it corresponds to an induction system $(E_\lambda)$, where $E_\lambda\in\CC(Z_\lambda)^\omega$. We claim that $i_* E\simeq \varinjlim_\lambda i_{\lambda*}E_\lambda$. Indeed, for a compact object  $F\in\CC(S)^\omega$, one has 
$$\map(F,\varinjlim_\lambda i_{\lambda*}E_\lambda)\simeq \varinjlim_\lambda\map(F,i_{\lambda*}E_\lambda)\simeq \varinjlim_\lambda\map(i_\lambda^*F,E_\lambda)\simeq\map(i^*F,E)\simeq\map(F,i_*E).$$
Here, the second-to-last equivalence is given by the canonical equivalence 
$$\varinjlim^{\prl^\omega}_\lambda\CC(Z_\lambda)\simeq \mathrm{Ind}(\varinjlim^{\cat}_\lambda\CC(Z_\lambda)^{\omega}).$$
Then the base change formula follows.
\end{proof}
Proposition\autoref{sdnmbgfjnbvghbnbhjnj} reduces the proof of the base change formula for projective maps in arbitrary sheaf theory to the case of sections. Taking it a step further, we can reduce it to a much easier case under some slight assumptions.
\begin{lem}\label{sadnfjksxcvbnhgfdscxzcvxx}
Let $\CC:\sch^{\rm op}\rightarrow\prl^\omega$ be a finitary coefficient theory that satisfies one of the following conditions:
\begin{enumerate}
    \item $\CC\in \mathbf{SHV}_\sharp$, and for any $S\in\Sch$, the objects in the image of the functor $\Sm_{/S}\rightarrow \CC(S)$ form a class of compact generators;
    \item $\CC\in \mathbf{SHV}_{\sharp,\mathbb P^1}$, and for any $S\in\Sch$, the objects in the image of the functor  $\Sm_{/S}\rightarrow \CC(S)$, together with their Tate twists, form a class of compact generators.
\end{enumerate}
 Let $f:X\rightarrow S$ be a map, and let $i:S\rightarrow X$ be a closed section of $f$. Consider
  an object $E\in\CC(X)$, and assume 
  that it is supported on $S$, i.e., $E|_{X-S}\simeq 0$. Then $E\simeq 0$ if and only if $f_*E\simeq 0$.
\end{lem}
\begin{proof}
The proofs for two cases $(1)$ and $(2)$ are similar, and we will just prove the statement for the unstable case $(1)$.
Fix a smooth scheme $U\rightarrow X$ lying over $X$. After restriction, we may assume that there is a factorization $U\rightarrow \mathbb A^n_X\rightarrow X$, such that the first map is \'etale, Form the following pullback squares
    $$\begin{tikzcd}
U' \arrow[d] \arrow[r]  & \mathbb A^n_X \arrow[d] \arrow[r] & X \arrow[d] \\
U_S \arrow[d] \arrow[r] & \mathbb A^n_S \arrow[d] \arrow[r] & S \arrow[d] \\
U \arrow[r]             & \mathbb A^n_X \arrow[r]           & X          
\end{tikzcd}$$
where the left horizontal maps are \'etale. The fiber product $$U'':=U'\times_{\mathbb A^n_X}U$$ is also \'etale over $\mathbb A^n_X$, and its fiber over $S$ is equivalent to $U_S\times_{\mathbb A^n_S}U_S$, whose diagonal is both closed and open in this fiber and is equivalent to $U_S$ . Removing the complement of the diagonal in $U''$, we obtain an open sub-scheme $W\subset U''$. The two projections $W\rightarrow U$ and $W\rightarrow U'$ are equivalences on the fibers over $S$. By the Nisnevich excision, there are equivalences 
$$E(U)\simeq E(W)\simeq E(U')\simeq f_*E(U_S)\simeq 0.$$
 We proved the statement.
\end{proof}
\begin{cor}\label{szdfxgchfdzsdfcx}
  In the setting of Lemma\autoref{sadnfjksxcvbnhgfdscxzcvxx}, assume that $f$ has universal base change. For a map $h:T\rightarrow S$, form the following pullback squares
    $$\begin{tikzcd}
T \arrow[d, "i'"'] \arrow[r, "h"]    & S \arrow[d, "i"] \\
X_T \arrow[d, "f'"'] \arrow[r, "h'"] & X \arrow[d, "f"] \\
T \arrow[r, "h"]                     & S               
\end{tikzcd}$$
Then the natural transformation ${\rm BC}:h'^*i_*\rightarrow i'_*h^*:\CC(S)\rightarrow\CC(X_T)$ is an equivalence.
\end{cor}
\begin{proof}
    By the assumption, the natural transformation $f'_*{\rm BC}$, which is homotopic to the 
    base change natural transformation of $h^*(fi)_*\simeq h^* id_*\rightarrow (f'i')_*h^*\simeq h^*$,
    is an equivalence. Then the result follows from Lemma\autoref{sadnfjksxcvbnhgfdscxzcvxx}.
\end{proof}
Just let $f:X\rightarrow S$ and $i:S\rightarrow X$ be as they are in Lemma\autoref{sadnfjksxcvbnhgfdscxzcvxx}.
Let $g:T\rightarrow X$ be a map, and let $h:T\rightarrow S$ denote the structure map. The two maps $g$ and $h$ define a map $q=({\rm id},g):T\rightarrow T\times_SX=:X_T$. Form the following pullback squares  
$$\begin{tikzcd}
T\times_{X_T}T \arrow[d] \arrow[r] & T \arrow[d, "i'"'] \arrow[r, "h"]    & S \arrow[d, "i"] \\
T \arrow[r, "q"] \arrow[rd]        & X_T \arrow[r, "h'"] \arrow[d, "f'"'] & X \arrow[d, "f"] \\
                                   & T \arrow[r, "h"]                     & S               
\end{tikzcd}$$
Corollary\autoref{szdfxgchfdzsdfcx} proves that $i$ has base change along $h'$. Therefore, we conclude that the base change transformation for $i$ along $g$ is an equivalence if the base change transformation of $i'$ along $q$ is also so. As a conclusion, we have that:
\begin{prop}\label{sdmnfnsjksdxzcvbgfdxzcvfx}
Let $\CC$ be a finitary coefficient theory that satisfies one of the two conditions in Lemma\autoref{sadnfjksxcvbnhgfdscxzcvxx}. Then the following assertions are equivalent:
\begin{enumerate}
    \item Projective maps have universal base change;
    \item Projective maps have  base change;
    \item Smooth projective maps and  closed immersions have base change;
    \item Relative projective spaces $\mathbb P^n_S\rightarrow S$ have base change, and the following is true: if a projective map $f:X\rightarrow S$ has universal base change, and $i:S\rightarrow X$ is a section of $f$, then $i$ has universal base change;
      \item Relative projective spaces $\mathbb P^n_S\rightarrow S$ have  base change, and the following is true: if a projective map $f:X\rightarrow S$ has universal base change, and $i:S\rightarrow X$ is a section of $f$, then $i$ has  base change;
    \item  Relative projective spaces $\mathbb P^n_S\rightarrow S$ have base change, and the following is true: if a projective map $f:X\rightarrow S$ has universal base change, and $i,s:S\rightarrow X$ are two closed sections of $f$, then $i$ has base change along $s$;
    \item  Relative projective spaces $\mathbb P^n_S\rightarrow S$ have base change, and the following is true: if a projective map $f:X\rightarrow S$ has universal base change, and $i,s:S\rightarrow X$ are two closed sections of $f$, then the projection $q:S\times_{i,X,s} S\rightarrow S$ has base change (observe that the two projections are equivalent).
\end{enumerate}
\end{prop}
\begin{proof}
The above argument shows that $(6)\Leftrightarrow (5)$.
The equivalences $(1)\Leftrightarrow (2)\Leftrightarrow (3)\Leftrightarrow (4)$ have already been proven, and the 
implications 
$(4)\Rightarrow (5)\Rightarrow (6)$  are trivial.  \\
The implication $(5)\Rightarrow(4)$. Let $f:X\rightarrow S$ be a projective map that has universal base change, and let $i,s:S\rightarrow X$ be two sections of $f$. They have base change by assumption, and we have to show the universality. Let $h:X'\rightarrow X$ be an arbitrary map, we want to show the pullback $i':S':=S\times_XX'\rightarrow X'$ has base change. Form the following commutative diagram
$$\begin{tikzcd}
S' \arrow[r, "i'"] \arrow[d]                      & X' \arrow[d, "{({\rm id},h)}"] \arrow[r] & S' \arrow[d, "i'"'] \arrow[r, "h'"] & S \arrow[d, "i"] \\
X' \arrow[r, "{({\rm id},ifh)}"] \arrow[d, "fh"'] & X'\times_SX \arrow[r, "f'"] \arrow[rd]   & X' \arrow[r, "h"] \arrow[rd, "fh"]  & X \arrow[d, "f"] \\
S \arrow[rr, "i"]                                 &                                          & X \arrow[r, "f"]                    & S               
\end{tikzcd}$$
such that all squares are Cartesian. In this diagram, two maps $({\rm id},h)$ and $({\rm id},ifh)$ are closed sections of the projection $X'\times_SX\rightarrow X'$, while the projection has universal base change, as it is the base change of $f$ along $fh$. This shows that $i'$ has base change. As a conclusion, $i$ has universal base change. The same argument guarantees that $s$ also has universal base change.\\
The equivalence $(6)\Leftrightarrow (7)$. The projection $S\times_{i,X,s}S\rightarrow S$ is the base change of $i$ along $s$, and therefore it has universal base change. This proves $(4)\Leftrightarrow(6)\Rightarrow (7)$. 
We then prove another direction of the implication.
By assumption, $f:X\rightarrow S$ has  universal base change; then so do ${\rm pr}_1,{\rm pr}_2:X\times_SX\rightarrow X$. Form the following commutative diagram
$$\begin{tikzcd}
S \arrow[d, "i"] \arrow[r, "i"]          & X \arrow[d, "\Delta"]                                       &                  \\
X \arrow[d] \arrow[r, "{(fi,{\rm id})}"] & X\times_SX \arrow[d, "{\rm pr}_1"'] \arrow[r, "{\rm pr}_2"] & X \arrow[d, "f"] \\
S \arrow[r, "i"]                         & X \arrow[r, "f"]                                            & S               
\end{tikzcd}$$
such that all squares are Cartesian. It follows that $i$ has base change.
\end{proof}

\subsection{Base change formula II: sheaf theory}
Let us  consider  sheaves on the big Nisnevich site $\Sch_{/S}$ of derived  schemes lying over a derived scheme $S$. The inclusion $a:\Sm_{/S}\subset\Sch_{/S}$ induces an adjoint pair 
$$\begin{tikzcd}
{\shv_{\Nis}(\Sm_{/S},\ani)} \arrow[r, "a_!", shift left] & {\shv_{\Nis}(\Sch_{/S},\ani)} \arrow[l, "a^*", shift left]
\end{tikzcd}$$
Here, the functor $a_!$ is given by the left Kan extension of the Yoneda functor $\Sm_{/S}\rightarrow {\shv_{\Nis}(\Sch_{/S},\ani)}$, and $a^*$ is the restriction functor.\\
We say that a map $A\rightarrow B$ of animated rings is \textit{Henselian surjective} if it is surjective on $\pi_0$, and the pair $(\pi_0A,{\rm ker}(\pi_0 A\rightarrow\pi_0 B))$ is a Henselian pair in the sense of \cite[\href{https://stacks.math.columbia.edu/tag/09XD}{Tag 09XD}]{stacks-project}.
We have the following result, which is originally due to Akhil Mathew.
\begin{prop}\cite[Proposition A.0.1]{Elmanto_2020}\label{CX DFSNMX CNDSX ZCN}
    Let $R$ be an animated ring, and let $F:\cring_R\rightarrow\ani$ be a functor of points defined on the $\infty$-category of animated $R$ algebras. Assume that
    \begin{enumerate}
        \item $F$ preserves filtered colimits;
        \item for every henselian surjection $A\rightarrow B$, the map $F(A)\rightarrow F(B)$ is an effective epimorphism;
        \item for every pair of henselian surjections $A\rightarrow C\leftarrow B$, the square
        $$\begin{tikzcd}
F(A\times_C B) \arrow[d] \arrow[r] & F(B) \arrow[d] \\
F(A) \arrow[r]                     & F(C)          
\end{tikzcd}$$
is Cartesian.
    \end{enumerate}
    Then $F$ is equivalent to the left Kan extension of its restriction $F|_{\Sm_R}$, where $\Sm_R$ is the $\infty$-category of smooth $R$-algebras.
\end{prop}
Then we have the following corollary.
\begin{cor}\label{cdnsahzx bhb bvbxv ccbxc}
Let $R\rightarrow B$ be a surjective map on $\pi_0$, and let $C$ be a smooth algebra lying over $B$, then the functor 
$F:\cring_R\rightarrow\ani, A\mapsto \map_B(C,A\otimes_RB)$
is left Kan extended from smooth $R$-algebras.
\end{cor}
\begin{proof}
We show that $F$ satisfies the conditions listed in Proposition\autoref{CX DFSNMX CNDSX ZCN}. The compactness of $C$ implies $(1)$. By the fact that the definition of Henselian surjectivity only involves underlying classical ring maps, and the fact that Henselian surjectivity is stable under quotients, see\cite[\href{https://stacks.math.columbia.edu/tag/09XD}{Tag 09XD},Lemma 15.11.9]{stacks-project}, we reduce to showing that the Yoneda functor $\map_B(C,-)$ sends a Henselian surjection to an epimorphism, which is \cite[\href{https://stacks.math.columbia.edu/tag/09XD}{Tag 09XD},Comment $\sharp$8770]{stacks-project}.
For the assertion $(3)$, it is given by the following Lemma\autoref{xzcndsjnxcbdsaaaa}.
\end{proof}
\begin{lem}\label{xzcndsjnxcbdsaaaa}
Let $A\rightarrow B\leftarrow C$ be surjective maps of animated $R$-algebras, and let $S$ be another $R$-algebra. Then we have the following equivalence 
$$(A\times_BC)\otimes_RS\simeq A\otimes_RS\times_{B\otimes_RS}C\otimes_RS.$$
\end{lem}
\begin{proof}
    We observe that the surjectivity guarantees that the fiber product formed  in $\cring_R$ coincides with that formed in the derived $\infty$-category $\mathbf{D}(R)$. Then we get the desired result.
\end{proof}
We also have the following global version of Lemma\autoref{xzcndsjnxcbdsaaaa}.
\begin{cor}\label{xnbhdsgyfvbdcjxz}
    Let $S$ be a derived scheme, and let $i:Z\rightarrow S$ be a closed immersion. Let $X/Z$ be a relative smooth derived scheme. Then the pushforward 
    $i_*h_X$ of the Yoneda object along 
    $i_*:\shv_{\rm Nis}(\sch_{/Z},\ani)\rightarrow\shv_{\rm Nis}(\Sch_{/S},\ani)$, which is also called the Weil restriction of $X$, is left Kan extended from smooth $S$-schemes.
\end{cor}
\begin{proof}
    The assertion is local to the base scheme, and then we reduce to Corollary\autoref{cdnsahzx bhb bvbxv ccbxc}.
\end{proof}

\begin{lem}\label{mnbx bbx vb bzxvb xcb}
    Let $i:Z\rightarrow S$ be a closed immersion of derived schemes. The following pushforwards
    $$i_*:\shv_{\rm Nis}(\Sm_{/Z},\ani)\rightarrow \shv_{\rm Nis}(\Sm_{/S},\ani),$$
    $$i^{\rm big}_*:\shv_{\rm Nis}(\sch_{/Z},\ani)\rightarrow \shv_{\rm Nis}(\sch_{/S},\ani),$$
    $$i_*:\shv_{\rm Nis}(\Sm_{/Z},\Spt)\rightarrow \shv_{\rm Nis}(\Sm_{/S},\Spt),$$
    $$i^{\rm big}_*:\shv_{\rm Nis}(\sch_{/Z},\Spt)\rightarrow \shv_{\rm Nis}(\sch_{/S},\Spt)$$
    preserve contractible colimits (and, of course, preserve all colimits for $\Spt$-valued sheaves) and are compatible with taking suspension spectra.
\end{lem}
\begin{proof}
    The contractible colimit-preserving property is given by \cite[Lemma 7.2.3, Lemma 7.2.5]{Khan2016}. The commutativity of  pushforwards along closed immersions with taking suspension spectra  is guaranteed by the universal property of stabilization. 
\end{proof}
We  have the following direct corollary
\begin{cor}\label{dfsnjsndsbzzzc}
    The following diagram
$$\begin{tikzcd}
{\shv_{\rm Nis}(\Sm_{/Z},\Spt)} \arrow[r, "i_*"] \arrow[d, "a_!"'] & {\shv_{\rm Nis}(\Sm_{/S},\Spt)} \arrow[d, "a_!"] \\
{\shv_{\rm Nis}(\sch_{/Z},\Spt)} \arrow[r, "i^{\rm big}_*"]                   & {\shv_{\rm Nis}(\sch_{/S},\Spt)}                 
\end{tikzcd}$$
is commutative.
\end{cor}
\begin{cor}\label{sdsffgfhdfdscxvcxb}
Let $f:S'\rightarrow S$ be a map and form the following pullback square
$$\begin{tikzcd}
Z' \arrow[d, "f'"'] \arrow[r, "i'"] & S' \arrow[d, "f"] \\
Z \arrow[r, "i"]                    & S                
\end{tikzcd}$$
where $i:Z\rightarrow S$ is a closed immersion. Then the induced natural transformation
$$f^*i_*\rightarrow i'_*f'^*:\shv(\Sm_{/Z},\Spt)\rightarrow\shv(\Sm_{/S'},\Spt)$$
is an equivalence.
\end{cor}
\begin{proof}
By Lemma\autoref{mnbx bbx vb bzxvb xcb}, the pushforward $i_*$ commutes with the inclusion $a_!$. The pullback also commutes with $a_!$ for naive reasons. So, this shows that we can check the base change equivalence for sheaves defined for all schemes. In this case, the pullbacks are just the restriction functor to the slicing categories, and clearly, the pushforward commutes with the slicing.
\end{proof}
\begin{defn}
    The $\infty$-category of \textit{fake motives} over $S$ is the $\infty$-category of $\mathbb P^1$-symmetric prespectra in $\shv_\Nis(\Sm_{/S},\Spt)$. We denote  the resulting category as $\msp^{\rm fake}(S)$. Denote by $L_{\rm mot}:\msp^{\rm fake}(S)\rightarrow\msp(S)$ the localization functor. The localization functor commutes with pullbacks.
\end{defn}
\begin{rmk}\label{xcbnvhgfdxcvbngfdzxzcvfdcx}
The pullbacks and pushforwards for fake motives are formed termwise. It follows that
fake  motives have base change for closed immersions. 
\end{rmk}

\subsection{Base change formula III: the proof}
In this subsection, we will complete the proof of the base change formula for projective maps for the theory of $\mathbb P^1$-motives $S\mapsto\msp(S)$. Applying Proposition\autoref{sdmnfnsjksdxzcvbgfdxzcvfx} and Theorem\autoref{zxcmdsanjsmzwszgfds}, it is enough  to show that:
\begin{prop}\label{dfgdrseasdxfdsdffgdsxcx}
Let 
$f:X\rightarrow S$ be a map that has universal base change.
Let $i,s:S\rightarrow X$ be two  closed sections of $f$. Form the following pullback square 
$$\begin{tikzcd}
S' \arrow[d, "q"'] \arrow[r, "q"] & S \arrow[d, "i"] \\
S \arrow[r, "s"]                  & X               
\end{tikzcd}$$
Then $q$ has base change, i.e., for any map $g:T\rightarrow S$,  form the following pullback diagram 
$$\begin{tikzcd}
T' \arrow[r, "q'"] \arrow[d, "g'"'] & T \arrow[d, "g"] \\
S' \arrow[r, "q"]                   & S               
\end{tikzcd}$$
Then the natural transformation ${\rm BC}:g^*q_*\rightarrow q'_*g'^*:\msp(S')\rightarrow\msp(T)$
is an equivalence.
\end{prop}
We will prove the proposition below. 
There are natural localization functors
$$L_{\rm mot}:\mathbf{MSp}^{\rm fake}(S)\rightarrow \msp(S),$$
which are compatible with pullbacks by definition. Our idea of the proof of the proposition is to descend the base change equivalence for sheaves, Corollary\autoref{sdsffgfhdfdscxvcxb} and Remark\autoref{xcbnvhgfdxcvbngfdzxzcvfdcx}, to motives.
\begin{cons}[An $\mathbb E_1$-algebra structure on $s^*i_*$]
 For a finite set $I$, denote by $X_I:=\prod^I_SX$  the $I$-th self product, and denote by $i_I:S\rightarrow X_I$ and $s_I:S\rightarrow X_I$ the corresponding diagonal maps induced by $i $ and $s$, respectively. Given a finite set map $\alpha:I\rightarrow J$, there is an induced map $d_\alpha:X_J\rightarrow X_I$ in the obvious way. We observe that $d_\alpha i_J\simeq i_I$ and $d_\alpha s_J\simeq s_I$. The counit 
 $$i_J^*d_\alpha^*i_{I*}\simeq i_I^* i_{I*}\rightarrow{\rm id}$$
 gives rise to a  map 
 $$d_\alpha^* i_{I*}\rightarrow i_{J*}$$
  by adjunction. 
  Composing on the left with $s_J^*$, we have a map 
  $$s_I^* i_{I*}\rightarrow s_J^*i_{J*}.$$
 Applying Corollary\autoref{szdfxgchfdzsdfcx} to the following pullback square
  $$\begin{tikzcd}
S \arrow[d, "i_J"] \arrow[r, "s_I"] & X_I \arrow[d, "i_J\times {\rm id}"] \\
X_J \arrow[r, "{\rm id}\times s_I"] & X_J\times_S X_I                  
\end{tikzcd}$$
we obtain a base change equivalence $({\rm id}\times s_I)^*(i_J\times {\rm id})_*\stackrel{\simeq}\rightarrow i_{J*}s^*_I$.
Composing the resulting base
change equivalence on the left with $s_J^*$ and on the
right  with $i_{I*}$,
we have that 
$$s_J^* i_{J*}s^*_I i_{I*}\simeq s_J^* ({\rm id}\times s_I)^*(i_J\times {\rm id})_*  i_{I*}
\simeq
s^*_{I\coprod J} i_{I\coprod J*}.$$
This defines a monoidal functor $\mathbf{FinSet}^{\coprod}\rightarrow \Fun^L(\msp(S),\msp(S))$, and 
using \cite[Proposition A.1.3]{Gepner_2015},
this defines an $\mathbb E_1$-algebra structure on $s^*i_*$. In particular, consider the map $\emptyset\rightarrow\{*\}$, its corresponding natural transformation is the unit 
$$\eta:{\rm id}\rightarrow s^*i_*.$$
\end{cons}
\begin{rmk}
One can write down the explicit formula for the multiplication structure on $s^*i_*$. Let  $\alpha:\emptyset\rightarrow \{*\}$, and in this case $d_\alpha=f:X_{\{*\}}=X\rightarrow X_\emptyset=S$ is just the structure map. The unit $\eta:{\rm id}\rightarrow s^*i_*$ is given by 
$$\eta:{\rm id}\simeq s^*f^*\stackrel{s^*(f^*\rightarrow i_*)}\longrightarrow s^* i_*,$$
where $f^*\rightarrow i_*$ is induced by $i^*f^*\simeq {\rm id}$.\\
Let $\beta:\{**\}\rightarrow \{*\}$, and in this case $\Delta=d_\beta:X_{\{*\}}=X\rightarrow X_{\{**\}}=X\times_SX$ is the diagonal map. The multiplication can be written as 
$$s^*i_*s^*i_*\xrightarrow[\simeq]{{\rm BC}^{-1}} s^*({\rm id}\times s)^* (i\times{\rm id})_* i_*\simeq s^* \Delta^* \Delta_* i_*\rightarrow s^* i_*.$$
\end{rmk}
\begin{cons}
For a map $q:S'\rightarrow S$, the pullback and pushforward of fake motives are denoted by $q^{0,*}$ and $q^0_*$, respectively.
Let $q$ be the map in Proposition\autoref{dfgdrseasdxfdsdffgdsxcx}.
By the base change formula for closed immersions, there is a canonical map 
$$\theta:L_{\rm mot}q^0_*q^{0,*}\simeq L_{\rm mot}s^{0,*} i^0_*\simeq s^* L_{\rm mot}i_*^0\rightarrow s^* i_* L_{\rm mot}.$$
The same adjunction argument as above shows that the map $\theta$ is compatible with the multiplication structures on both sides, in the sense that: for a finite set $I$, we have the following  map
$$\theta_I:L_{\rm mot}(q_{*}^0 q^{0,*})^I\simeq L_{\rm mot}s^{0,*}_I i^0_{I,*}\simeq s_I^*L_{\rm mot} i^0_{I,*}\rightarrow s_I^* i_{I,*}L_{\rm mot},$$
 this recovers $\theta$ when $I=\{*\}$, and the assignment $I\mapsto \theta_I$ is contravariant functorially in $I$.\\
We construct a functor $\mathscr K^0_S:\msp^{\rm fake}(S')\rightarrow\msp(S)$ as follows: for a fake motive $V$, consider the simplicial diagram 
$$[n]\mapsto s^*i_* L_{\rm mot}(q^0_*q^{0,*})^nq^0_* V\in\msp(S),$$
where the maps in the diagram are induced by the functoriality of the assignment $I\mapsto \theta_I$, and the $\mathbb E_1$-algebra structure on $s^*i_*$.
Taking the colimit, we get an object $\mathscr K^0_S(V)\in\msp(S)$, and this defines a colimit-preserving functor 
$$\mathscr K^0_S:\msp^{\rm fake}(S')\rightarrow\msp(S).$$
\end{cons}
\begin{lem}
    The functor $\mathscr K^0_S$ naturally factors through the localization $L_{\rm mot}:\msp^{\rm fake}(S')\rightarrow\msp(S')$. We denote by $\mathscr K_S$ the resulting functor $\msp(S')\rightarrow \msp(S)$.
\end{lem}
\begin{proof}
    For an object $W\in\msp^{\rm fake}(S)$, the image $\mathscr K_S^0(q^{0,*}W)\in\msp(S)$ is equivalent to $s^* i_* L_{\rm mot}W$. Indeed, by definition, the motive $\mathscr K_S^0(q^{0,*}W)$ is computed by the following geometric realization 
    $$\mathscr K^0_S(q^{0,*}W)=\Big\lvert[n]\mapsto s^*i_* L_{\rm mot}(q^0_*q^{0,*})^nq^0_* q^{0,*}W\Big\rvert.$$   
Note that in this case, the simplicial diagram splits with the colimit $s^*i_* L_{\rm mot} W$.\\
On the other hand,the $\infty$-category $\msp^{\rm fake}(S')$ is compactly generated by free objects  ${\rm Fr}_n h_U$, where $n\in\N$, and $h_U$ is the  sheaf of spectra represented by a smooth relative scheme $U/S'$. As the free construction commutes with pullback, one can assume that $U\simeq U'\times_SS'$ is obtained by pulling back a smooth relative scheme $U'/S$ along $S'\rightarrow S$. An elementary blow-up excision relation is locally given by the blow-up square of the zero section $0\rightarrow\mathbb A^n$ under colimits. In particular, the kernel of the localization $\msp^{\rm fake}(S')\rightarrow \msp^{\rm fake}(S')^{\rm ebue}$ to the subcategory of objects having elementary blow-up excisions is generated by pulling back elementary blow-up excision relations in $\msp^{\rm fake}(S)$. For a sheaf $\mathscr{F}$ over $S'$, assuming that it is obtained by pulling back from $S$, the functor $\mathscr K_S^0$ also sends the stabilization map 
${\rm Fr}_{n+1}(\mathscr{F}\otimes (\mathbb P^1/{\rm pt}))\rightarrow{\rm Fr}_n(\mathscr{ F})$
to an equivalence. Therefore, the kernel of the motivic localization $L_{\rm mot}:\msp^{\rm fake}(S')\rightarrow\msp(S')$ vanishes along $\mathscr K^0_S$. It follows that $\mathscr K_S^0$ admits a factorization through $L_{\rm mot}$.
\end{proof}
The following corollary is directly deduced from the lemma.
\begin{cor}
  The natural transformation $\mathscr K_S q^*\rightarrow s^* i_*$ is an equivalence.  
\end{cor}
\begin{lem}\label{sdfdfghfdswasd}
    The construction of $\mathscr K_S$ is compatible with base change in $S$, i.e., for any map $u:T\rightarrow S$, the natural map $u^* \mathscr K_S\rightarrow\mathscr  K_T u^*$ is an equivalence.
\end{lem}
\begin{proof}
    This can be deduced directly from the definition and Corollary\autoref{szdfxgchfdzsdfcx}.
\end{proof}
\begin{proof}[Proof of Proposition\autoref{dfgdrseasdxfdsdffgdsxcx}]
We first show that $q_*$ is a retract of $\mathscr K_S$. The equivalence $sq\simeq iq$ gives the counit map 
$$q^*s^*i_*\simeq q^*i^* i_*\rightarrow q^*.$$
Applying this to the construction of ${\mathscr K}_S $, we have the following map 
$$e_W:q^*{\mathscr K}_S (W)\rightarrow\Big\lvert [n]\mapsto q^* L_{\rm mot} (q^0_*q^{0,*})^nq^0_*W\Big\rvert\simeq \Big\lvert [n]\mapsto  L_{\rm mot} (q^0_*q^{0,*})^{n+1}W\Big\rvert\stackrel{\simeq}\rightarrow W.$$
By adjunction, we obtain a map 
$$\tau_W:{\mathscr K}_S (W)\rightarrow q_* W.$$
On the other hand, there is also a map on the opposite direction
$$\sigma_W: q_*W\stackrel{\eta_{q_*W}}\rightarrow s^* i_* q_* W\simeq {\mathscr K}_S  q^* q_* W\stackrel{{\mathscr K}_S \epsilon_W}\rightarrow {\mathscr K}_S W.$$
Here， $\epsilon$ is the counit map.\\
It remains to show that $\tau_W\sigma_W\simeq {\rm id}_{q_*W}$. Consider the composition $\tau_W\sigma_W:q_*W\rightarrow {\mathscr K}_S W\rightarrow q_*W$. By adjunction, it corresponds to 
$e_W\circ q^* \sigma_W:q^*q_*W\rightarrow W$. By the definition of $\sigma_W$, we have that 
$$e_W\circ q^* \sigma_W\simeq e_W\circ q^* ({\mathscr K}_S (\epsilon_ W) \eta_{q_*W})\simeq \epsilon_W \circ e_{q^*q_*W}\circ q^*\eta_{q_*W}\simeq \epsilon_W.$$
It turns out that the image of $\tau_W\sigma_W$ under  the adjoint equivalence $\map(q_*W,q_*W)\simeq\map(q^*q_*W,W)$ is the counit $\epsilon_W$. Equivalently, $\tau_W\sigma_W$ is equivalent to the identity. \\
We then show the base change for $q$. For any $E\in\msp(S')$,
the retraction  above and  Lemma\autoref{sdfdfghfdswasd} give the following commutative diagram 
$$\begin{tikzcd}
g^*q_*E \arrow[d, "{\rm BC}"'] \arrow[r, "g^*\sigma_E"] \arrow[rr, "{\rm id}", bend left] & g^*{\mathscr K}_S E \arrow[d, "\simeq"] \arrow[r, "g^*\tau_E"] & g^*q_*E \arrow[d, "{\rm BC}"] \\
q'_*q'^*E \arrow[r, "\sigma_{g'^*E}"] \arrow[rr, "{\rm id}"', bend right]                 & \mathscr K_{S'}g'^*E \arrow[r, "\tau_{g'^*E}"]              & q'_*g'^*E                    
\end{tikzcd}$$
A quasi-inverse of ${\rm BC}$ is $$g^*\tau_E\circ(\text{an inverse of the middle vertical map})\circ \sigma_{g'^*E}.$$
\end{proof}
\begin{cor}
    The natural transformation $\tau:\mathscr K_S\rightarrow q_*$ constructed in the proof of Proposition\autoref{dfgdrseasdxfdsdffgdsxcx} is an equivalence.
\end{cor}
\begin{proof}
    For any motivic spectrum $W\in\msp(S)$, we have that 
    $\tau_{q^*W}:\mathscr K_S q^*W\stackrel{\simeq}\rightarrow q_*q^*W$ is an equivalence. On the other hand, as $q$ is a closed immersion, the essential image of $q^*$ generates $\msp(S')$ under colimits. The colimit-preserving property of both source and target implies that $\tau$ is an equivalence.
\end{proof}
\begin{thm}\label{bgfvdsxzfdvcxdsfgh}
    Let $f:X\rightarrow S$ be a projective map, and let $g:S'\rightarrow S$ be an arbitrary map. Form the following pullback square
    $$\begin{tikzcd}
X' \arrow[d, "g'"'] \arrow[r, "f'"] & S' \arrow[d, "g"] \\
X \arrow[r, "f"]                    & S                
\end{tikzcd}$$
Then the base change comparison 
$${\rm BC}:g^*f_*\rightarrow f'_*g'^*:\msp(X)\rightarrow\msp(S')$$
is an equivalence.
\end{thm}
\begin{proof}
Apply Proposition\autoref{sdmnfnsjksdxzcvbgfdxzcvfx} and Proposition\autoref{dfgdrseasdxfdsdffgdsxcx}.
\end{proof}
\subsection{Projection formula and exchange}
Let $f:X\rightarrow S$ be a projective  map, and let $E\in\mathbf{MSp}(X)，F\in\msp(S)$. We have a natural map 
$${\rm PF}:f_*E\otimes F\rightarrow f_*(E\otimes f^*F).$$
In this section, we will show the equivalence of the map ${\rm PF}$.\\
Since both sides of $\mathrm{PF}$ preserve colimits in each
variable, we may  take $F= q_\sharp 1_U$ for a smooth map $q:U\rightarrow S$. It is enough to show the equivalences of the following map: 
$${\rm PF}:f_*E\otimes q_\sharp 1_U\rightarrow f_*(E\otimes f^* q_\sharp 1_U).$$
Consider the following pullback square
$$\begin{tikzcd}
U' \arrow[d, "q'"'] \arrow[r, "f'"] & U \arrow[d, "q"] \\
X \arrow[r, "f"]                    & S               
\end{tikzcd}$$
By the projection formula and the base change for the $\sharp$-pushforward, 
we obtain
$${\rm PF}:f_*E\otimes q_\sharp 1_U\simeq q_\sharp q^*f_*E\stackrel{\simeq}\rightarrow q_\sharp f'_*q'^*E\stackrel{{\rm Ex}}\rightarrow f_*q'_\sharp q'^*E\simeq f_*(E\otimes f^*q_\sharp 1_U).$$
Here, the map ${\rm Ex}:q_\sharp f'_*\rightarrow f_*q_\sharp'$ is given by the adjunction.
We have the following result.
\begin{thm}\label{xmjsnzcbnxszxsvg}
    The natural transformation ${\rm Ex}$ given above is an equivalence.
\end{thm}
We observe that the exchange equivalence implies the projective projection formula.
\begin{thm}
    The map  ${\rm PF}$  above is an equivalence.
\end{thm}
Now, we are going to prove Theorem\autoref{xmjsnzcbnxszxsvg}. 
We need some technical preparation. 
\begin{lem}\label{xz cbdsszx cxbx}
Let $S$ be a  derived scheme that is  Noetherian  and of finite dimension. For any point $s\in S$, we denote by $\OO^h_{S,s}$ its Nisnevich local ring at $s$, i.e., the Henselianization of $\OO_{S,s}$, and we denote by 
$h_s:\spec \OO^h_{S,s}\rightarrow S$ the induced map.
Let $E\in\mathbf{MSp}(S)$ be a motive. 
If the pullback $h^*_sE\simeq 0$ for any $s\in S$, then $E$ is vanishing.
\end{lem}
\begin{proof}
 By the Yoneda lemma, we just need to show that for any $n\in\Z$, the $\mathbb P^1$-looping $\Omega^\infty_{\mathbb P^1}(E(n))$ is vanishing as a sheaf of spectra.\\
 Now, we let $\cG:\Sm^{\rm op}_{/S}\rightarrow \Spt$ be a sheaf such that for any $s\in S$, the pullback $h^*_s\cG:\Sm_{/\OO^h_{S,s}}^{\rm op}\rightarrow\Spt$ is vanishing. We want to show that $\cG$ is vanishing. Let $X$ be a smooth scheme lying over $S$, and $\OO^h_{X,x}$ a Nisnevich local ring in $X.$ By the universal property of the Henselianization, we know that the induced map 
 $h_{X,x}:\OO^h_{X,x}\rightarrow X\rightarrow S$ factors through a unique Nisnevich local scheme $\spec\OO^h_{S,s}$. It follows that the pullback   $h^*_{X,x}\cG$
 as a sheaf on $\Sm_{/\OO^H_{X,x}}$ is vanishing.\\
 In order to show that $\cG$ is vanishing, we demonstrate that the restriction of $\cG$ to the small Nisnevich site of $X$ is vanishing.
 We let $\cG_X:\Nis_X^{\rm op}\rightarrow \Spt$ be the resulting sheaf defined on the small Nisnevich site. Here, $\Nis_X$ is the $\infty$-category of Nisnevich maps over $X$.
 The argument above implies that $\cG_X$ has vanishing stalks. By the finite dimensional assumption, we have that the associated $\infty$-topos has finite homotopy dimension, thus it is hypercomplete.  In particular, $\cG_X$ is vanishing, as it is $\infty$-connective. It then follows that $\cG\simeq 0$, and the proof is complete. 
\end{proof}
\begin{lem}\label{zxzsdazxccdsazxcvfdsxcdxcdxccdx}
   Let $R$ be a Henselian local animated ring, and $A$ be an \'etale algebra over $R$. Then， up to isomorphism, there is a  decomposition 
   $$A=\prod_{i=1}^n A_i\times B,$$
   such that each $A_i$ is finite \'etale, and that $B\otimes_R R/\mathfrak m\simeq 0$, where $\mathfrak m$ is the maximal ideal of $R$. 
\end{lem}
\begin{proof}
    This is \cite[\href{https://stacks.math.columbia.edu/tag/04GE}{Tag 04GE}, Lemma 10.153.5 and Lemma 10.153.7]{stacks-project}.
\end{proof}
\begin{lem}\label{ghhgfddfgvcxsdfgvcxzdsdf}
    Let $i:Z\rightarrow S$ be a closed immersion, and let $j:U\rightarrow S$ be an open immersion. Form the following pullback square
    $$\begin{tikzcd}
Z_U \arrow[d, "j'"'] \arrow[r, "i'"] & U \arrow[d, "j"] \\
Z \arrow[r, "i"]                     & S               
\end{tikzcd}$$
The exchange map ${\rm Ex}:j_\sharp i'_*\rightarrow i_*j'_\sharp$ is an equivalence.
\end{lem}
\begin{proof}
First, consider a special case: the $0$-section closed immersion $i:S\rightarrow \mathbb P^1_S$, and $j:U\subset S$ is an open subscheme. Form the following pullback square
$$\begin{tikzcd}
U \arrow[d, "j"'] \arrow[r, "i'"] & \mathbb P^1_U \arrow[d, "j_0"] \\
S \arrow[r, "i"]                  & \mathbb P^1_S                 
\end{tikzcd}$$
and the right vertical map is the map $j_0:=j\times{\rm id}:U\times\mathbb P^1\rightarrow S\times\mathbb P^1$. We claim that for this diagram, the exchange map 
${\rm Ex}:j_{0\sharp}i'_*\rightarrow i_*j_\sharp$ is an equivalence. Indeed, both the source and the target are supported on the closed subset $S\subset \mathbb P^1_S$, by the base change formula. So, by the proof of Lemma\autoref{szdfxgchfdzsdfcx}, the pushforward along $\pi:\mathbb P^1_S\rightarrow S$ is conservative on motives supported on $S$. We have to show that $\pi_*{\rm Ex}:\simeq \pi_*j_{0\sharp}i'_*\rightarrow \pi_*i_*j_\sharp$ is an equivalence. Note that there are equivalences 
$\pi_* j_{0\sharp}i'_*\simeq j_\sharp\pi_* i'_\sharp\simeq j_\sharp$ and $\pi_* i_* j_\sharp\simeq j_\sharp$. It follows that $\pi_*{\rm Ex}$ is an equivalence; then so is ${\rm Ex}$.\\
Then, consider the case where $s:Z\rightarrow S$ is a closed immersion locally defined by a function $f$ on $S$. Localizing $S$ in the Zariski topology, we may assume that $S=\spec R$, and $Z=\spec R/f$ for some $f\in\pi_0 R$. We have a pullback square
$$\begin{tikzcd}
Z \arrow[d, "s"'] \arrow[r, "s"] & S \arrow[d, "f"] \\
S \arrow[r, "i"]                 & \mathbb P^1_S   
\end{tikzcd}$$
Pulling back the exchange equivalence ${\rm Ex}: j_{0\sharp}i_*'\stackrel{\simeq}\rightarrow i_*j_\sharp$  along $f$, we have that
$$f^*{\rm Ex}:f^*j_{0\sharp}i_*'\stackrel{\simeq}\rightarrow f^*i_*j_\sharp.$$
 Using the base change formula for $f_*$ and $\sharp$-pushforwards, we have that $f^*{\rm Ex}$ is equivalent to the exchange map 
$${\rm Ex}:j_\sharp s'_*\stackrel{\simeq}\rightarrow s_* j'_\sharp$$
associated with the following pullback square
$$\begin{tikzcd}
Z_U \arrow[d, "j'"'] \arrow[r, "s'"] & U \arrow[d, "j"] \\
Z \arrow[r, "s"]                     & S               
\end{tikzcd}$$
Finally, applying the same induction procedure with the proof of Proposition\autoref{sdnmbgfjnbvghbnbhjnj}, one can generalize the exchange equivalence for arbitrary closed immersions.
\end{proof}
\begin{proof}[Proof of Theorem\autoref{xmjsnzcbnxszxsvg}]
 Note that for the $\sharp*$-exchange, the source $U$ is  compatible with the Zariski localization, so we assume that $U$ is also affine, and $q$ factors through an affine space 
$$q:U\rightarrow \mathbb A^n_S\rightarrow S.$$
Here, the second map is just the projection, and the first map is \'etale. Observe that we also have another decomposition of $q$:
$$q:U\rightarrow\mathbb P^n_S\rightarrow S.$$
This  gives rise to the following pullback squares
$$\begin{tikzcd}
U' \arrow[r] \arrow[d, "f'"] \arrow[r, "r'"] \arrow[rr, "q'", bend left] & \mathbb P^n_X \arrow[d, "f''"] \arrow[r, "\pi_X"] & X \arrow[d, "f"] \\
U \arrow[r, "r"] \arrow[rr, "q"', bend right]                            & \mathbb P_S^n \arrow[r, "\pi_S"]                  & S               
\end{tikzcd}$$
To prove the exchange equivalence for the outer
rectangle, it suffices to prove it for each of the
two smaller squares, respectively.
For the right square, this follows from
ambidexterity for projective spaces (Theorem\autoref{zxcmdsanjsmzwszgfds}). We reduce to the case that $q$ is \'etale.\\
Now, assume that $q$ is an \'etale map. 
We then simplify the map $f$. As $f$ is projective,  we can choose a very ample line bundle $\cL$, and then we decompose $f$ by the immersion of $X$ to the linear system of $\cL$. We have the following decomposition
$$f:X\rightarrow |\cL|\rightarrow S.$$
The same argument above shows that, we can assume that $f$ is a closed immersion.\\
So, we replace $f$ with a closed immersion $i:Z\rightarrow S$. By a similar argument as Proposition\autoref{sdnmbgfjnbvghbnbhjnj}, one can reduce to the case that $i$ is finitely presented.
By the trick of Noetherian approximation, c.f.,\cite[Th\'eor\`eme 8.8.2]{EGAIV3}, or \cite[Theorem C.9]{TT90} for a slightly stronger version, or \cite[Theorem 4.4.2.2.]{lurie2018spectral} for a derived version, there is a finite type derived $\Z$-scheme $S_0$, together with a pullback square
$$\begin{tikzcd}
U_0' \arrow[r, "q_0'"] \arrow[d, "r_0'"'] & U_0 \arrow[d, "r_0"] \\
Z_0 \arrow[r, "q_0"]                      & S_0                 
\end{tikzcd}$$
such that $i_0$ is a closed immersion, and $r_0$ is \'etale, and there is a map $S\rightarrow S_0$, such that the pullback of the above diagram along $S\rightarrow S_0$ gives $i,i',q,q'$.\\
Using the projective base change formula Theorem\autoref{bgfvdsxzfdvcxdsfgh}, and the functoriality of pullbacks, without loss of generality, we assume that $S$ is a finite type derived  scheme lying over $\Z$. In particular, it is Noetherian and of  dimension $\dim R=n$.  Then, using Lemma\autoref{xz cbdsszx cxbx}, we can localize $S$ at a local ring in the Nisnevich topology, i.e., we assume that $S=\spec R$, for some finite dimensional Noetherian Henselian animated ring. So, Lemma\autoref{zxzsdazxccdsazxcvfdsxcdxcdxccdx} implies that $U$ can be written as a disjoint union of \'etale schemes $$U\simeq \coprod_{i=1}^n U_i\coprod V,$$
where $U_i$ is finite \'etale, hence smooth projective over $S$, and the structure map of $V$ factors through $\spec R-\mathfrak m$, where $\mathfrak m$ is the unique closed point. For $U_i$,
the exchange equivalence is also given by the projective ambidexterity. So, applying Lemma\autoref{ghhgfddfgvcxsdfgvcxzdsdf}, we can replace $U$ with $V$, and replace $S$ with $\spec R-\mathfrak m$. Of course, we replace $Z$ with $Z\cap\spec R-\mathfrak m$.\\
Note that the dimension of $X$ is $n-1$, and we can repeat the above procedure. By induction, we finally reduce to the case  $X=\spec R$, where $R$ is a $0$-dimensional Henselian animated local ring,  $V$
is an \'etale affine object lying over $R$, and $Z$ is a closed subscheme of $X$. In this case, $V$ is a finite disjoint union of finite \'etale $X$-schemes,  so $V\rightarrow X$ is itself finite \'etale. The exchange is given by the ambidexterity. The proof is complete.
\end{proof}
\subsection{The motivic six-functor formalism}\label{rfgcdfghvbjnbfgbcv}
We fix the  geometric setup $(\sch,I,P)$, where $I$ is the class of open immersions and $P$ is the class of projective maps. 
\begin{proof}[Proof of Theorem\autoref{existenceof6ff}]
    This is a direct corollary of Theorem\autoref{xmndfjsksmxnncbndhs}, Theorem\autoref{xzmnsajhbxs}, Theorem\autoref{bgfvdsxzfdvcxdsfgh} and Theorem\autoref{xmjsnzcbnxszxsvg}.
\end{proof}
In particular, we have 
\begin{cor}\label{sdfcghfddscx}
    Let $f: X\rightarrow S$ be a classically locally finite type map, and let $g:S'\rightarrow S$. Form the following pullback square
    $$\begin{tikzcd}
X' \arrow[r, "f'"] \arrow[d, "g'"'] & S' \arrow[d, "g"] \\
X \arrow[r, "f"]                    & S                
\end{tikzcd}$$
We have 
\begin{enumerate}
    \item Base change formula $$g^*f_!\stackrel{\simeq}\rightarrow f'_!g'^*;$$
    \item Projection formula 
    $$f_!(\cF\otimes f^*\cG)\stackrel{\simeq}\rightarrow f_!\cF\otimes\cG.$$
    \item Smooth purity. A smooth map is cohomologically smooth. If $f$ is smooth, the natural map
    $$f^*\cF\otimes f^!1_S\stackrel{\simeq}\rightarrow f^!\cF$$
    is an equivalence for any $\cF$. Moreover, there is a canonical equivalence $f^!1_S\simeq\Th_X(\Omega_{X/S})$.
\end{enumerate}
\end{cor}
\begin{proof}
    The proof is straightforward.
\end{proof}
We also have the following result.
\begin{cor}
    Let $i:Z\rightarrow X$ be a closed immersion; we have a canonical equivalence 
    $$\mathbf{MSp}(Z)\simeq\Mod_{i_*1_Z}(\mathbf{MSp}(X)).$$
\end{cor}
\begin{proof}
The functor   $i_*$ is conservative.
    Then, this is given by the base change formula, the projection formula, and the Barr-Beck-Lurie theorem.
\end{proof}

\subsection{Proper ambidexterity}
Let $f:X\rightarrow S$ be a classically locally finite type map, and assume that it is separated. We form the following commutative diagram
$$\begin{tikzcd}
X \arrow[r, "\Delta"] & X\times_SX \arrow[d, "\pi_2"] \arrow[r, "\pi_1"] & X \arrow[d, "f"] \\
                      & X \arrow[r, "f"]                                 & S               
\end{tikzcd}$$
such that the square is Cartesian. By the base change formula, we have that $$c_f:f^*f_!\simeq\pi_{2,!}\pi_1^*:\msp(X)\rightarrow\msp(X).$$
Composing with $\pi_{1*}$, and applying the adjunction, one has
$$d_f:f_!\pi_{1,*}\rightarrow f_*\pi_{2,!}\pi_1^*\pi_{1*}\rightarrow f_*\pi_{2!}.$$
Therefore, we have 
a map 
$$\alpha_f:f_!\stackrel{\simeq}\rightarrow f_!\pi_{1,*}\Delta_*\stackrel{d_f\Delta_*}\rightarrow f_*\pi_{2,!}\Delta_*\simeq f_*\pi_{2,!}\Delta_!\simeq f_*.$$
Here, we use the fact that $\Delta$ is a closed immersion and, of course, is projective.
We have the following result.
\begin{prop}\label{sdfghdfsazxcsddfxcvrsdfzxsdf}
    If $f$ is proper, then the map $\alpha_f$ given above is an equivalence. As a consequence, $f$ is weakly cohomologically proper. 
\end{prop}
\begin{proof}
 We prove the equivalence of $\alpha_f$.   Both $f_!$ and $f_*$ are colimit-preserving by the definition of $f_!$ and the fact that the pushforward of Nisnevich sheaves preserves colimits. To show that $\alpha_f$ is an equivalence, it is enough to check that on compact generators $M(T)\in\msp(X)$, where $h:T\rightarrow X$ runs over smooth schemes lying over $X$. By Zariski descent, we can assume that the image $U\subset X$ of $h:T\rightarrow X$ is quasi-projective over $S$. By the following derived version of  Chow's Lemma\autoref{nbhgdfjskmcxnfbhhdjs}, there is a  projective map $\pi:X'\rightarrow X$, such that $\pi^*U\rightarrow U$ is an equivalence. 
 Denote by $h':\pi^*T\simeq T\rightarrow X'$ the induced map.
 It turns out that we have the following equivalences
 $$\alpha_f(h_\sharp 1_T):f_!h_\sharp 1_T\simeq (f\pi)_!h'_\sharp 1_T\simeq(f\pi)_*h'_\sharp 1_T\simeq f_*h_\sharp 1_T.$$
 Then we conclude that $\alpha_f$ is an equivalence.
\end{proof}
\begin{lem}[Chow's Lemma]\label{nbhgdfjskmcxnfbhhdjs}
Let $f:X\rightarrow S$ be a proper map of derived schemes. Then, for any point $x\in X$, there is an open subscheme $j:U\subset X$ that is an open neighborhood of $x$, and a projective map $\pi:X'\rightarrow X$, such that 
\begin{enumerate}
    \item The base change ${\rm pr}_1:U\times_XX'\rightarrow U$ is an equivalence;
    \item The map $\pi$ is projective;
    \item The map $f\circ\pi$ is projective.
\end{enumerate}
\end{lem}
\begin{proof}
Denote by $f_{\rm cl}:X_{\rm cl}\rightarrow S_{\rm cl}$ the classical truncation of $f$. Using the classical Chow's lemma, \cite[Corollary 2.6]{Conrad2007Nagata}, there is an affine neighborhood $x\in U_{\rm cl}=\spec \pi_0R\subset X_{\rm cl}$, a projective map $\pi_{\rm cl}:X'_{\rm cl}\rightarrow X_{\rm cl}$, such that the pullback of $U_{\rm cl}$ to $X'_{\rm cl}$ is isomorphic to $U_{\rm cl}$, and the composition $f_{\rm cl}\circ \pi_{\rm cl}:X'_{\rm cl}\rightarrow S_{\rm cl}$ is projective.
 Without loss of generality, we can assume that $U_{\rm cl}$ is dense in $X'_{\rm cl}$.
There is a closed immersion $i_{\rm cl}:X'_{\rm cl}\rightarrow\mathbb P^n_{S_{\rm cl}}$, and we denote  by $i'_{\rm cl}:=(\pi_{\rm cl},i_{\rm cl}):X'_{\rm cl}\rightarrow X_{\rm cl}\times_{S_{\rm cl}}\mathbb P^n_{S_{\rm cl}}=\mathbb P^n_{X_{\rm cl}}$ the induced map, which is also a closed immersion.\\
The induced  map $i'_{\rm cl}|_{U_{\rm cl}}:U_{\rm cl}\rightarrow\mathbb P^n_{X_{\rm cl}}$ corresponds to a line bundle $\cL_{\rm cl}$ over $U_{\rm cl}$, together with a surjection $\phi_{\rm cl}:\pi_0R^{\oplus n+1}\rightarrow \cL_{\rm cl}$.
Let $U\simeq\spec R$ be the unique open subscheme in $X$ whose classical truncation is $U_{\rm cl}$. Applying \cite[Corollary 7.2.2.19]{lurie2017higher}, the base change along  $R\rightarrow\pi_0R$ gives rise to an equivalence of homotopy categories of vector bundles
$$(-)\otimes_{R}\pi_0R:{\rm hVect}(U)\rightarrow {\rm hVect}(U_{\rm cl}).$$
This guarantees that there is a unique (up to homotopy) map of vector bundles $\phi:R^{\oplus n+1}\rightarrow \cL$ lifting $\phi_{\rm cl}$, which corresponds to a lifting $i_0:U\rightarrow\mathbb P^n_S $ of $i'_{\rm cl}|_{U_{\rm cl}}$. We define the map 
$i'_0=(j,i_0):U\rightarrow X\times_S\mathbb P^n_S$ to be the one  given by  the inclusion  $U\subset X$ and $i_0$, and let $X'$ be the scheme-theoretic image of $i'_0$ , in the sense of \cite[Definition 4.7.2]{gardner2025noteidealsderivedgeometries}. We denote by $\pi:X'\rightarrow X$ and $i:X'\rightarrow\mathbb P^n_S$ the projections to the first and second factors, respectively. It is obvious that $\pi$ is a projective map and is an equivalence after restricting to $U$. Moreover, the map $i$ is a closed immersion because its classical truncation is isomorphic to $i_{\rm cl}$. It follows that $X'$ is projective over $S$.
\end{proof}
We have the following direct corollaries.
\begin{cor}[Ambidexterity for smooth proper maps]
 Let $f:X\rightarrow S$ be a smooth proper map. Then there are natural equivalences 
 $$f_!\simeq f_\sharp\Sigma^{-\Omega_{X/S}}\simeq f_*.$$
\end{cor}
\begin{cor}\label{sdfgfdsfdaZxcvgfdf}
    Let $f:X\rightarrow S$ be a smooth proper map. Then $M(X)=f_\sharp 1_X$ is dualizable in $\msp(S)$.
\end{cor}
\subsection{Tate stability and Gysin compositions}
In the $\mathbb A^1$-motivic homotopy theory, there is a
canonical equivalence $\Th_X(\cE)\simeq \pi_\sharp i_*1_X$, where $i:X\rightarrow E$ is the $0$-section, and $\pi:E\rightarrow X$ is the projection. Here, we let $E$ be the total space of $\cE$. In this subsection,
we show the following $\mathbb P^1$-version of the equivalence. Park has proven a similar result in the setting of \textit{saturated logarithmic motivic homotopy theory}; see \cite{park2026poincaredualitylogarithmicmotivic} for basic constructions and stories.
\begin{cons}
Let $S$ be a derived scheme, and $\cE$ be a vector bundle lying over $S$. The Thom space construction $\cE\mapsto \Th_S(\cE)$ can be uniquely extended to a symmetric monoidal functor $$\Th:{\rm K}(S)\rightarrow\mathbf{MSp}(S).$$
Here, ${\rm K}(S)$ is  Quillen's algebraic $K$-theory of $S$. On the other hand, we can also construct another functor from the $K$-theory to motivic spectra. Denote by $E=\sym_S^\bullet\cE^*$  the total space of $\cE$. Let $i:S\rightarrow E$ be the $0$-section, and $\pi:E\rightarrow S$ be the bundle projection. We define a motive
$${\rm T}(\cE):=\pi_\sharp i_*1_S\in\mathbf{MSp}(S).$$
For instance, we have a functor 
$${\rm T}:{\rm BGL}(S)\rightarrow\mathbf{MSp}(S),\cE\mapsto{\rm T}(\cE).$$
The left hand term is just the anima of vector bundles lying over $S$.
\end{cons}
\begin{rmk}\label{jhgfdsadfgnhgfd}
One can also give an equivalent definition of the motive ${\rm T}(\cE)$ as follows. Let $\overline{E}$ be the projective bundle $\mathbb P_S(\cE\oplus\OO_S)$. Let $i'$ and $\pi'$ be the $0$-section of $\overline{ E}$ and the bundle projection of $\overline{E}$ to $S$, respectively. Then we have a natural equivalence 
$${\rm T}(\cE)\simeq \pi'_\sharp i'_*1_S.$$
Indeed, the following pullback squares
$$\begin{tikzcd}
S \arrow[d] \arrow[r, "i"] \arrow[rr, "i", bend left] & E \arrow[d] \arrow[r] & E \arrow[d, "j"] \\
S \arrow[r, "i"] \arrow[rr, "i'"', bend right]         & E \arrow[r, "j"]      & \overline E     
\end{tikzcd}$$
give the equivalence 
$i'^*j_\sharp\simeq i^*$ by the base change for $\sharp$-pushforwards. Passing to the right adjoints, we have a natural equivalence 
$i_*\simeq j^*i'_*$. Then, we have the following map
$$j_\sharp j^* i'_*1_S\stackrel{\simeq}\rightarrow j_\sharp i_* 1_S\rightarrow j_*i_* 1_S\simeq i'_* 1_S.$$
The middle map is an equivalence. This can be checked after taking the pullback to the affine pieces by the Zariski descent and the base change along the open immersions. Applying the functor $\pi'_\sharp$, we get the desired result.
\end{rmk}

\begin{prop}[Tate stability]\label{hgbfdsgfdsdfcx}
 There is a  natural equivalence $\theta:\Th\stackrel{\simeq}\rightarrow {\rm T}$.  
\end{prop}
\begin{proof}
    We want to show that there is a natural equivalence ${\rm T}(\cE)\otimes{\rm T}(\cF)\simeq {\rm T}(\cE\oplus \cF)$ for any vector bundles $\cE$ and $\cF$.
    Let $E$ and $F$ be the total spaces of $\cE$ and $\cF$, respectively, and let $i:S\rightarrow E$, $s:S\rightarrow F$, $\pi:E\rightarrow S$, $q:F\rightarrow S$ be $0$-sections and bundle projections, respectively. We want to show that there is a natural equivalence
    $${\rm T}(\cE)\otimes{\rm T}(\cF)=\pi_\sharp i_* 1_S\otimes q_\sharp s_* 1_S\simeq p_\sharp t_*1_S={\rm T}(\cE\oplus \cF).$$
    Here we let $t$ and $p$ be the $0$-section and the bundle projection of the direct sum bundle $E\times_SF$.
    Let ${\rm pr}_i$ be the projection of $E\times_SF$ to the $i$-th factor for $i=1,2$.\\
We first construct a comparison map 
$$m:{\rm T}(\cE)\otimes {\rm T}(\cF)\rightarrow {\rm T}(\cE\oplus \cF)$$
as follows: using the base change formula and the projection formula for the $\sharp$-pushforward, we have a natural equivalence
$$\pi_\sharp i_* 1_S\otimes q_\sharp s_* 1_S\simeq p_\sharp({\rm pr}_1^*i_* 1_S\otimes {\rm pr}^*_2 s_* 1_S),$$
and then the natural map 
$${\rm pr}_1^*i_* 1_S\otimes {\rm pr}^*_2 s_* 1_S\rightarrow t_* 1_S$$
    defines the desired comparison map. 
    One can see that this is an equivalence using the  base change formula and the projection formula.
    This shows that the functor ${\rm T}$ is  symmetric monoidal.\\
    Taking the right adjoint of the base change formula for $\sharp$-pushforwards shows that the construction of ${\rm T}$ is compatible with the smooth base change.\\
We then try to construct a natural transformation $\theta:{\rm Th}\rightarrow{\rm T}$. Consider the compactified version of the definition of ${\rm T}$ given by Remark\autoref{jhgfdsadfgnhgfd}. 
We have a natural map $\alpha:M(\overline{E})\rightarrow {\rm T}(\cE)$. We form the following commutative diagram of motives 
$$\begin{tikzcd}
M(\mathbb P(\cE)) \arrow[r, "i_\infty"] \arrow[d] & M(\overline E) \arrow[r, "\alpha"] & {\rm T}(\cE) \\
M(\overline E-S) \arrow[ru, "j"']                 &                                    &             
\end{tikzcd}$$
We show that the composition $\alpha j$ is   null homotopic, i.e., we want to show the map 
$$\pi_\sharp j_\sharp 1_{\overline{E}-0}\rightarrow\pi_\sharp i_* 1_S$$
is   null homotopic. By adjunction, we need to show that the map $1_{\overline{E}-0}\rightarrow j^* i_* 1_S$
is  null homotopic. This is deduced by the  base change for $\sharp$-pushforwards by taking the left adjoint together with Zariski descent.\\
Now, we have a natural transformation $$\theta:{\rm Th}\rightarrow {\rm T}.$$
It remains to show that this is an equivalence. This is given by the ambidexterity for the smooth projective maps.
\end{proof}
\begin{prop}\label{xcvbgfddxzcgbvcxfgbv}
    The equivalence $\theta$ above is symmetric monoidal.
\end{prop}
\begin{proof}
Recall that, in \cite{AHI25}, a strict normal crossing pair (SNC for short) $(X,\partial X)$ is a cube $$\partial X:\Box^{I,\rm op}\rightarrow\Sm_{/S},J\mapsto \partial_JX$$ such that $\partial_\emptyset X=X$ and 
\begin{enumerate}
    \item $\partial X$ is strongly Cartesian in $\sch_{/S}$;
    \item  For any $x\in I$, the map $\partial_{\{x\}}X\rightarrow X$ is a smooth divisor, and all intersections are transversal。
\end{enumerate}
Denote by $\Sm^{\rm snc}_{/S}$ the $\infty$-category of SNC pairs. For an SNC pair $(X,\partial X)$, we define $X/\partial X\in\msp(S)$ as the total cofiber of the cube $\partial X$. This defines a functor from $\Sm_{/S}^{\rm snc}$ to $\msp(S)$. If $i:S\rightarrow X$ is a closed section of the structure map $f:X\rightarrow S$, which is disjoint from the boundary $\partial X$, then the map $f_\sharp 1_X\rightarrow f_\sharp i_*1_S$ factors through $\Theta:X/\partial X\rightarrow f_\sharp i_* 1_S$.\\
Now, consider the $\infty$-category  $\Sm^{\rm snc,pt}_{/S}$ of triples $(X,\partial X, i)$, where $(X,\partial X)$ is an SNC pair, and $i:S\rightarrow X$ is a closed section of the structure map $f:X\rightarrow S$. The map $\Theta$ defines a natural transformation 
$$\Theta_{(X,\partial X,i)}:X/\partial X\rightarrow f_\sharp i_*1_S.$$
By the same argument as the proof of Proposition\autoref{hgbfdsgfdsdfcx}, the functor $(X,\partial X,i)\mapsto f_\sharp i_* 1_S$ is symmetric monoidal. By \cite[Construction 2.3]{AHI25}, the functor $(X,\partial X,i)\mapsto X/\partial X$ is also symmetric monoidal. The transformation $f_\sharp\mathbf1_X\to f_\sharp i_*\mathbf1_S$ is symmetric monoidal by the  base change and projection formulae. Since the section is disjoint from the boundary, applying the symmetric monoidal total cofiber construction to the induced morphism of boundary cubes yields a symmetric monoidal transformation $\Theta$. When $X$ is a projective bundle and $\partial X$ is its hyperplane bundle at  infinity, the construction of $\Theta$ recovers the natural transformation $\theta$.\\
The symmetric monoidal structure on the Thom space functor is
defined as follows: let $\cE:=\{\cE_i\}_{i\in I}$ be a finite set of vector bundles lying over $S$. By \cite[Proposition 3.6]{AHI25}, there is an SNC triple $(\mathbb B(\cE),\partial \mathbb B(\cE),i)$,
and functorial maps 
$$\begin{tikzcd}
\prod_{i\in I}\mathbb P(\cE_i\oplus\OO) & \mathbb B(\cE) \arrow[r] \arrow[l] & \mathbb P(\bigoplus_{i\in I}\cE_i\oplus\OO)
\end{tikzcd},$$
in which both  maps are birational maps and identify the open affine bundle. Passing to the total cofiber,
we have  equivalences induced by the maps of SNC triples
$$\begin{tikzcd}
\bigotimes_i\Th(\cE_i) & \mathbb B(\cE)/\partial \mathbb B(\cE) \arrow[r, "\simeq"] \arrow[l, "\simeq"'] & \Th(\bigoplus_{i\in I}\cE_i)
\end{tikzcd}$$

Applying $\Theta$ to the above maps, we obtain the following commutative diagram
$$\begin{tikzcd}
\bigotimes_i\Th(\cE_i) \arrow[d, "\theta"'] & \mathbb B(\cE)/\partial \mathbb B(\cE) \arrow[r, "\simeq"] \arrow[l, "\simeq"'] \arrow[d, "\Theta"] & \Th(\bigoplus_{i\in I}\cE_i) \arrow[d, "\theta"] \\
\bigotimes_i{\rm T}(\cE_i)                  & f_\sharp i_*1_S \arrow[l, "\simeq"'] \arrow[r, "\simeq"]                                            & {\rm T}(\bigoplus_{i\in I}\cE_i)                
\end{tikzcd}$$
where the vertical maps are equivalences, and the symmetric monoidality of $\theta $ follows.

\end{proof}

\begin{cor}
Let $i:Z\rightarrow X$ be a closed immersion in $\Sm_{/S}$. For a vector bundle $\cE$ lying over $Z$, denote  by ${\rm T}_Z(\cE):=(f\circ i)_\sharp{\rm T}(\cE)$. Then, the composition 
$$f_\sharp 1_X\stackrel{{\rm gys}_{Z/X}}\rightarrow \Th_Z(\cN_{Z/X})\stackrel{f_\sharp\theta}\rightarrow{\rm T}_Z(\cN_{Z/X}) $$
is canonically equivalent to the map $f_\sharp 1_X\rightarrow f_\sharp i_*1_Z\simeq{\rm T}_Z(\cN_{Z/X})$ induced by the natural map $1_X\rightarrow i_*1_Z$.
\end{cor}
\begin{proof}
 This assertion is Nisnevich local in $X$; therefore, we replace $X$ with one of its Nisnevich covers such that $i$ admits a retraction $\pi:X\rightarrow Z$, and $\pi$ factors through $X\stackrel{\pi'}\rightarrow N_{Z/X}\rightarrow Z$. Here, $N_{Z/X}$ is the total space of $\cN_{Z/X}$, and $\pi'$ is \'etale. The existence of such a decomposition is provided by \cite[\href{https://stacks.math.columbia.edu/tag/0H1G}{Tag 0H1G}]{stacks-project}. Without loss of generality, we can therefore replace $X$ with a vector bundle $E$ lying over $Z$. Moreover, we can also assume that $E\simeq \mathbb A^n_Z$ is a trivial vector bundle because the assertion is Zariski local in $Z$. In this case, the equivalence is guaranteed by the normalization principle \cite[Theorem 3.10]{tang2026mathbfp1motivicgysinmap} for Gysin maps and Remark\autoref{jhgfdsadfgnhgfd}.
\end{proof}
\begin{rmk}[Six-functor-theoretic Gysin map]\label{hsbnfdvcfdcxbvcb}
 The Tate stability for $\mathbf{MSp}$ also provides a functorial description of Gysin maps and these compositions. Indeed, let $f:X\rightarrow S$ be a smooth relative derived scheme, and $i:Z\rightarrow X$ be a closed immersion, such that the composition $g:=f\circ i$ is smooth. We can define a six-functor theoretic Gysin map $${\rm gys}^{\rm 6FF}_{Z/X}:f_\sharp 1_X\rightarrow\Th_Z(\cN_{Z/X})$$ as the natural map $f_\sharp 1_X\rightarrow f_\sharp i_* 1_Z$.
By construction, these Gysin maps are coherently
compatible with composition.
\end{rmk}
\begin{rmk}[The geometric Gysin maps]
We call the Gysin map ${\rm gys}_{Z/X}$ defined in Tang's
 thesis\cite{tang2026mathbfp1motivicgysinmap}
 the geometric Gysin map.
He proved the functoriality of $2$-fold  compositions
of Gysin maps
in the universal $\mathbb P^1$-unstable motivic category $\PS(S)$ and left the case of
arbitrary compositions for future work. The geometric Gysin functoriality in $\PS(S)$ implies that in $\msp(S)$. We hope that this higher composition coherence is true, and is compatible with the composition coherence of the six-functor theoretic Gysin maps.
\end{rmk}
Moreover, we would like to strengthen the two remarks above into a conjecture, which predicts that the structures of Gysin compositions are, in fact, unique up to contractible choices. Before that, we want to characterize Gysin maps via a set of axioms.
\begin{defn}
    A \textit{Gysin concento} consists of
    a class of maps $$\{g^S_{Z/X}:M(X)\rightarrow\Th_X(\cN_{Z/X})\}_{S,Z,X}$$,
    where the index runs over $S\in\Sch$, $Z,X\in\Sm_{/S}$, and closed immersions $i:Z\rightarrow X$,  together with the following data of homotopy coherence:
    \begin{enumerate}
        \item Functoriality. Form a pullback square 
        $$\begin{tikzcd}
Z' \arrow[r, "i'"] \arrow[d, "f'"'] & X' \arrow[d, "f"] \\
Z \arrow[r, "i"]                    & X                
\end{tikzcd}$$
in $\Sm_{/S}$.
Then, the induced square
$$\begin{tikzcd}
M(X') \arrow[d] \arrow[r, "g^S_{Z'/X'}"] & \Th_{Z'}(\cN_{Z'/X'}) \arrow[d] \\
M(X) \arrow[r, "g^S_{Z/X}"]              & \Th_Z(\cN_{Z/X})               
\end{tikzcd}$$
is commutative and compatible with vertical compositions;
\item Normalization principle. Let $\cE$ be a vector bundle over $S$.
Consider the projective space bundle $\mathbb P_S(\cE\oplus\OO)$.
The map 
$$g^S_{S/\mathbb P(\cE\oplus \OO)}:M(\mathbb P(\cE\oplus \OO))\rightarrow \Th_{\mathbb P(\cE\oplus \OO)}(\cN_{S/\mathbb P(\cE\oplus \OO)})\simeq M(\mathbb P(\cE\oplus \OO))/1_S$$
is  equivalent to the map induced by the identity $\mathbb P(\cE\oplus \OO)\rightarrow \mathbb P(\cE\oplus \OO)$, which is functorial in $S$ and $\cE$;
\item Base change. Let $h:S'\rightarrow S$ be a map, and let $i:Z\rightarrow X$ be a closed immersion in $\Sm_{/S}$. Denote $i':Z'\rightarrow X'$ to be the pullback of $i$ along $h$. Then, the following diagram
$$\begin{tikzcd}
h^*M(X) \arrow[d, "\simeq"'] \arrow[r, "h^*g^S_{Z/X}"] & h^*\Th_Z(\cN_{Z/X}) \arrow[d, "\simeq"] \\
M(X') \arrow[r, "{g^S_{Z'/X'}}"]                       & \Th_{Z'}(\cN_{Z'/X'})                  
\end{tikzcd}$$
is commutative and is functorial in $i$ and $h$.
    \end{enumerate}
    We denote by $\mathbf{GysCon}$ the $\infty$-category of Gysin concenti.
\end{defn}
It is obvious that $\mathrm{gys}^{6{\rm FF}}\in\mathbf{GysCon}$, and therefore the $\infty$-category is non-empty.
\begin{conj}
There is a unique way (up to a contractible space of choices) to endow Gysin compositions with a higher coherent structure. More precisely, there is an equivalence $$\mathbf{GysCon}\simeq\{*\}.$$

\end{conj}

\section{Integral $p$-adic cohomologies}
In this section, we will show that the six-functor formalism for motivic spectra $\msp$ is compatible with the six-functor formalism for solid prismatic F-Gauges constructed by \cite{kipp2026sixfunctorformalismsyntomiccohomology}.
\subsection{Motives with coefficients}
\begin{defn}
 Let $\CC\in\alg(\prl^{\rm stab})$ be a symmetric monoidal  presentable stable $\infty$-category. The $\infty$-category of \textit{motives with coefficients in $\CC$} over $S$ is defined as $\msp(S,\CC):=\msp(S)\otimes\CC\in\alg(\prl^{\rm stab})$.  
\end{defn}
Unwinding the definition, $\msp(S,\CC)$ can be viewed as the $\infty$-category of symmetric $\mathbb P^1$-spectra of $\CC$-valued  Nisnevich sheaves with elementary blow-up excisions. For such a $\CC$, there is a unique symmetric monoidal colimit-preserving functor $\Spt\rightarrow\CC$. This induces a symmetric monoidal colimit-preserving functor
$$\Psi^\CC_S:\msp(S)\rightarrow\msp(S,\CC).$$
By definition, the functor is compatible with pullbacks and $\sharp$-pushforwards along smooth maps. Therefore, we have a pre-motivic geometry structure on $\msp_\CC:S\mapsto\msp(S,\CC)$, and the class of functors $\Psi^\CC_S$ uniquely defines a map of pre-motivic geometries
$$\Psi^\CC:\msp\rightarrow\msp_\CC.$$
We have the following examples.
\begin{exmp}
\begin{enumerate}
    \item $\CC=\mathbf{D}(R)$, the derived category of modules over a discrete ring $R$. In this case, we write the $\infty$-category $\msp(S,\mathbf{D}(R))$ as $\mathbf{MA}(S,R)$, and refer to it as the $\infty$-category of \textit{$R$-linear abelian motives}. We denote by $\mathbf{MA}_R$ the corresponding pre-motivic geometry. 
     \item $\CC=\mathbf{D}(R)^\wedge_p$, the $p$-completion of $\mathbf{D}(R)$. In this case, we write the $\infty$-category $\msp(S,\mathbf{D}(R)^\wedge_p)$ as $\mathbf{MA}(S,R)^\wedge_p$, and refer to it as the $\infty$-category of \textit{$p$-adic $R$-linear abelian motives}. We denote by $\mathbf{MA}^\wedge_R$ the corresponding pre-motivic geometry. 
    \item $\CC=\fil\Spt$, the $\infty$-category of filtered spectra, where the symmetric monoidal structure is given by the \textit{Day convolution}. In this case, we write the $\infty$-category $\msp(S,\fil\Spt)$ as 
    $\fil\msp(S)$, and refer to it as the $\infty$-category of \textit{filtered motives}. We denote by $\fil\msp$ the corresponding pre-motivic geometry.
\end{enumerate}
\begin{prop}
    There is a canonical motivic six-functor formalism on $\msp_\CC$. Moreover,  the  map $\Psi^\CC:\msp\rightarrow\msp_\CC$ of pre-motivic geometries is a map of motivic geometries.  
\end{prop}
\begin{proof}
 We will give an explicit construction for the six-functor formalism on $\msp_\cC$. For a map $f:X\rightarrow S$, define 
    $f^*_\CC\simeq f^*\otimes{\rm id}_\CC$, whose right adjoint gives $f_{\CC,*}\simeq f_*\otimes{\rm id}_\CC$. For a smooth map  $g:Y\rightarrow T$,  define
    $g_{\CC,\sharp}:=g_\sharp\otimes{\rm id}_\CC$. It is easy to see that it is a left adjoint of $g^*_\CC$. We define $g_{\CC,!}:=g_!\otimes{\rm id}_\CC$. For 
    a closed immersion
    $i:Z\rightarrow W$, 
    define $i_{\CC,!}:=i_{\CC,*}$. One can directly check that these data define a motivic six-functor formalism  on $\msp_{\CC}$, and the map $\Psi^\CC$ is a map of motivic geometries.
\end{proof}
\end{exmp}
\subsection{Comparison}
Throughout this subsection, we fix a prime number $p$.
Let $S$ be a derived $p$-adic  formal scheme.
Denote by $\prismcrys^\solid(S):=\mathbf{D}(S^{\Prism,\solid})$, $\textbf{Gauge}_\Prism^\solid(S):=\mathbf{D}(S^{\cN,\solid})$, and $\textbf{F-Gauge}^\solid_\Prism(S):=\mathbf{D}(S^{\rm syn,\solid})$; c.f., \cite{kipp2026sixfunctorformalismsyntomiccohomology}.  
Recall that we have six-functor formalisms for $\prismcrys^\solid$, $\mathbf{Gauge}_\Prism^\solid$, and $\textbf{F-Gauge}_\Prism^\solid$, respectively. 
Moreover, they have canonical structures of motivic geometries from the construction. We refer to \cite[Section 4]{kipp2026sixfunctorformalismsyntomiccohomology} for details.\\
All cohomologies are defined via cohomology stacks. More precisely, we define  cohomologies as follows.
\begin{defn}[Kipp]
Let $S$ be a derived formal scheme. We define:
\begin{enumerate}
    \item The \textit{prismatic cohomology} $$\Prism^{[n]}_S\{m\} :=\map(\OO_{S^{\Prism,\solid}},\OO_{S^{\Prism,\solid}}\{m\}\otimes\mathcal{ I}^n),$$ where $\mathcal{ I}$ is the Hodge-Tate line bundle, and $\{m\}$ is the $m$-th Breuil-Kisin line bundle;
    \item The \textit{Nygaard filtration} $$\fil_\cN^\bullet\Prism^{[n]}_S\{m\} :=\pi_*(\OO_{S^{\cN,\solid}}\{m\}\otimes\mathcal{ I}^n),$$ where $\pi:S^{\cN,\solid}\rightarrow \mathbb A^1/\Gm$ is the structure map;
    \item The \textit{syntomic cohomology}
    $${\rm R\Gamma}_{\rm syn}(S,\Z_p(m)):=\map(\OO_{S^{\rm syn,\solid}},\OO_{S^{\rm syn,\solid}}(m)),$$
    where $(m)$ is the $m$-th Breuil-Kisin line bundle.
\end{enumerate}
\end{defn}
\begin{rmk}[Bhatt-Lurie 1 vs Bhatt-Lurie 2 vs Kipp]
Let $S $ be a derived $p$-adic formal scheme.\begin{enumerate}
    \item 
In \cite{bhatt2022prismatizationpadicformalschemes}， Bhatt-Lurie defined cohomologies using the algebraic version of  prismatization/Nygaardification/syntomification. One can see that Bhatt-Lurie's definition is naturally equivalent to the Kipp's definition given above, by the construction
of solidification of cohomology stacks, see \cite[Section 3]{kipp2026sixfunctorformalismsyntomiccohomology}. 
\item 
On the other hand, in \cite[Section 4.4]{bhatt2022absoluteprismaticcohomology}, Bhatt-Lurie defined cohomologies only via the prismatization of the terminal formal scheme $\spf\Z_p$, i.e., the moduli stack of Cartier-Witt divisors $\mathrm{WCart}=\Z_p^\Prism$. We denote by $\Prism'_S$ the resulting prismatic cohomology, and there is a canonical map 
$$\beta_S:\Prism'_S\rightarrow\Prism_S,$$
compatible with Breuil-Kisin twists, Hodge-Tate twists and Nygaard filtrations. One can show that, if $S$ is quasi-syntomic, then $\beta_S$ is an equivalence. In general, the map $\beta_S$ is not an equivalence, and exhibits the target as a sheafification of the source in the quasi-syntomic topology.
\item By comparing the induced map on diffracted Hodge cohomology, one can show that $\beta_S$ induces an equivalence on Nygaard completions 
$$\hat\beta_S:\hat\Prism'_S\rightarrow\hat\Prism_S.$$
See \cite[Section 5.5]{bhatt2022absoluteprismaticcohomology}.
\item 
Applying the following Remark\autoref{szdxfcgfddcx}, we conclude that the three definitions of syntomic cohomology coincide。
\end{enumerate}
    
\end{rmk}
For a derived scheme $X$, we denote by $X^\wedge_p:=X\times_{\Z}\spf\Z_p$ its $p$-completion.
\begin{prop}
Let $S$ be a derived scheme.
Then,
\begin{enumerate}
    \item There is a motivic $\Einf$-ring   spectrum $\mathbf{E}^\Prism_S\in\msp(S)$ that represents the absolute prismatic cohomology ${\rm R\Gamma}(U,\mathbf{E}^\Prism_S(m))\simeq \Prism_{U^\wedge_p}\{m \}$;
    \item The motivic spectrum $\mathbf{E}^\Prism_S$ admits a filtration 
    $\fil_\cN^\bullet \mathbf{E}^\Prism_S\rightarrow \mathbf{E}^\Prism_S$ in $\msp(S)$, where $\fil_\cN^\bullet \mathbf{E}^\Prism_S$ represents the Nygaard filtration ${\rm R\Gamma}(U,\filn^\bullet\mathbf{ E^\Prism}_S(m))\simeq\filn^{\bullet+m}\Prism_{U^\wedge_p}\{m\}$.  Moreover, $\filn^\bullet\mathbf E^\Prism_S$ has a natural $\Einf$-ring structure in the $\infty$-category $\fil\msp(S)$ of filtered motivic spectra;
      \item There is a motivic $\Einf$-ring   spectrum $\mathbf{E}^{\hat\Prism}_S\in\msp(S)$ that represents the Nygaard completed absolute prismatic cohomology ${\rm R\Gamma}(U,\mathbf{E}^{\hat\Prism}_S(m))\simeq \hat\Prism_{U^\wedge_p}\{m \}$;
      \item    The motivic spectrum $\mathbf{E}^{\hat{\Prism}}_S$ admits a filtration 
    $\fil_\cN^\bullet \mathbf{E}^{\hat\Prism}_S\rightarrow \mathbf{E}^{\hat\Prism}_S$ in $\msp(S)$, where $\fil_\cN^\bullet \mathbf{E}^{\hat\Prism}_S$ represents the Nygaard filtration ${\rm R\Gamma}(U,\filn^\bullet\mathbf{ E^{\hat\Prism}}_S(m))\simeq\filn^{\bullet+m}{\hat\Prism}_{U^\wedge_p}\{m\}$.  Moreover, $\filn^\bullet\mathbf E^{\hat\Prism}_S$ has a natural $\Einf$-ring structure in the $\infty$-category $\fil\msp(S)$ of filtered motivic spectra;
     \item There is a motivic $\Einf$-ring   spectrum $\mathbf{E}_S^{\rm syn}\in\msp(S)$ that represents the syntomic cohomology ${\rm R\Gamma}(U,\mathbf{E}^{\rm syn}(m))\simeq{\rm R\Gamma}_{\rm syn}(U^\wedge_p,\Z_p(m))$. 
\end{enumerate}
\end{prop}
\begin{proof}
    The construction of motivic spectra is given in \cite[Construction 4.4]{tang2026mathbfp1motivicgysinmap}
\end{proof}
\begin{rmk}\label{szdxfcgfddcx}
    Let $X$ be a $p$-adic derived formal scheme, its syntomic cohomology ${\rm R\Gamma}_{\rm syn}(X,\Z_p(m))$ is defined by the Frobenius fiber
    $${\rm R\Gamma}_{\rm syn}(X,\Z_p(m)):={\rm fib}(\filn^m\Prism_X\{m\}\stackrel{\varphi\{m\}-{\rm can}}\longrightarrow \Prism_X\{m\}),$$
    where $\varphi\{m\}$ is the prismatic Frobenius map, see \cite[Section 5.7]{bhatt2022absoluteprismaticcohomology}, and ${\rm can}$ is just the naive one. Note that the right-hand term is compatible with the corresponding Nygaard-completed version, and we can show that the induced map 
    $${\rm R\Gamma}_{\rm syn}(X,\Z_p(m))\stackrel{\simeq}\rightarrow{\rm fib}(\filn^m\hat{\Prism}_X\{m\}\stackrel{\varphi\{m\}-{\rm can}}\longrightarrow \hat\Prism_X\{m\})$$
    is an equivalence.
\end{rmk}
We have defined a filtered motive that represents Nygaard-filtered prismatic cohomology. There is also a non-filtered one to represent it. The key point of this construction is that the \textit{first Chern class map} of the prismatic cohomology canonically factors through the first
stage of the Nygaard filtration. This construction is due to Binda-Lundemo-Merci-Park, given in \cite[Theorem 3.20]{binda2024logarithmicprismaticcohomologymotivic}.
\begin{cons}\label{dsdvbgdzcvxdd}
For a relative $p$-adic derived formal scheme $X/S$, denote by $$c_1^{\Prism}:{\rm R\Gamma}(X,\Gm)[-1]\rightarrow \filn^1\Prism_X\{1\}$$ the\textit{ prismatic first Chern class map}, c.f., \cite[Notation 7.5.3]{bhatt2022absoluteprismaticcohomology}. Let $X$ be the projective line $\mathbb P^1_S$, we have a map 
 $$c_1^\Prism:{\rm Pic}(\mathbb P^1)\rightarrow \filn^1\Prism_{\mathbb P^1/{\rm pt}}\{1\},$$
 and the value $c_1^\Prism(\OO(1))$ defines a map 
 $\mathbb P^1/{\rm pt}\rightarrow \Omega^\infty_{\mathbb P^1/{\rm pt}}\filn^1\mathbf{E}^\Prism_S\{1\}$ in $\PS(S)$. By the multiplicativity of the Nygaard filtration,
 we have a sequential spectrum in $\PS(S)$ (and therefore a symmetric spectrum by Corollary\autoref{dfgcxfdzsdsxz}):
 $$\mathbf{E}_S^{\rm Fil\Prism}:=(\Omega^\infty_{\mathbb P^1/{\rm pt}}\filn^n\mathbf{E}^\Prism_S\{n\})_{n\geq 0}.$$
The same procedure also defines a motivic spectrum $\mathbf{E}_S^{\rm Fil\hat\Prism}$, by replacing the Nygaard-filtered prismatic cohomology with its Nygaard-completion.
\end{cons}
\begin{rmk}
    Let $X$ be a smooth scheme lying over $S$, and let $n\in\Z$. We have that 
    $$\map(M(X),\mathbf{E}_S^{\rm Fil\Prism}(n))\simeq\filn^n\Prism_{X}\{n\},$$
    and 
    $$\map(M(X),\mathbf{E}_S^{\rm Fil\hat\Prism}(n))\simeq\filn^n\hat\Prism_{X}\{n\}.$$
\end{rmk}
\begin{rmk}\label{dsnbbvxcbcxzxfc}
    The canonical map ${\rm can}:\filn^n\Prism_X\{n\}\rightarrow\Prism_X\{n\}$ and the prismatic Frobenius map ${\varphi}\{n\}:\filn^n\Prism_X\{n\}\rightarrow\Prism_X\{n\}$ canonically lift to maps of $\Einf$-motivic spectra
    $${\rm can}:\mathbf{E}_S^{\rm Fil\Prism}\rightarrow\mathbf{E}_S^{\Prism},{\ }\varphi:\mathbf{E}_S^{\rm Fil\Prism}\rightarrow\mathbf{E}_S^{\Prism}.$$
The definition of syntomic cohomology gives rise to the following exact sequence of motivic spectra
$$\mathbf{E}_S^{\rm syn}\longrightarrow \mathbf{E}_S^{\rm Fil\Prism}\stackrel{\varphi-{\rm can}}\longrightarrow\mathbf{E}_S^{\Prism}.$$
Observe that the map $\mathbf{E}^{\rm syn}_S\rightarrow  \mathbf{E}_S^{\rm Fil\Prism}$ preserves  $\Einf$-ring structures.
By Remark\autoref{szdxfcgfddcx}, the same result holds in the
Nygaard-completed case.
\end{rmk}

By the universality of $\msp$, we  have maps of pre-motivic geometries 
$$\Psi^\Prism:\msp\rightarrow\prismcrys^\solid,$$$$\Psi^{\rm syn}:\msp\rightarrow\textbf{F-Gauge}_\Prism^\solid,$$
and
$$\Psi^\cN:\msp\rightarrow\fil\msp\rightarrow \mathbf{Gauge}^{\solid}_{\Prism}.$$
\begin{thm}\label{asdfghfdsaZXvgfdsczsv}
    The maps $\Psi^\Prism$, $\Psi^\cN$, and $\Psi^{\rm syn}$ are maps of motivic geometries.
\end{thm}
\begin{proof}

By definition, we only need to show that $\Psi^\Prism$, $\Psi^\cN$, and $\Psi^{\rm syn}$ respect pushforwards along closed immersions. Fix a closed immersion $i:Z\rightarrow S$. By Zariski descent, without loss of generality, we assume that $S=\spec R$  and $Z=\spec A$  are affine, where the corresponding animated ring map $R\rightarrow A$ is a closed immersion.
There are natural transformations 
$$\theta^\Prism:\Psi^\Prism_S i_*\rightarrow i_*\Psi^\Prism_Z:\msp(Z)\rightarrow\prismcrys^\solid(S),$$
$$\theta^{\rm syn}:\Psi_S^{\rm syn} i_*\rightarrow i_*\Psi_Z^{\rm syn}:\msp(Z)\rightarrow\textbf{F-Gauge}_\Prism^\solid(S),$$
induced by adjunction.
Our task is to show that $\theta^\Prism$ and $\theta^{\rm syn}$ are equivalences.\\
Consider the prismatic cohomology. Using \cite[Proposition 3.1.4]{Khan_2019}, one can deduce that the class of pullbacks $i^*M(U)$, where $U$ runs over smooth schemes lying over $S$, generates $\msp (Z)$ under colimits. Therefore, it is enough to show that, for any smooth scheme $U\rightarrow S$, the map 
$$\theta^\Prism:\Psi^\Prism_S i_*i^*M(U)\rightarrow i_*\Psi^\Prism_Z i^*M(U)$$
is an equivalence. By the projection formula, symmetric monoidality of $\Psi^\Prism$, and the commutativity of pullbacks and $\Psi^\Prism$, we reduce to showing the equivalence of the following  map 
$$ \Psi^\Prism_S(M(U))\otimes \Psi^\Prism_S(i_*1^{\rm mot}_Z)\simeq \Psi^\Prism_S(M(U)\otimes i_*1^{\rm mot}_Z)\rightarrow i_*\Psi^\Prism_Z i^*M(U)\simeq i_*i^*\Psi^\Prism_S M(U)\simeq \Psi^\Prism_S M(U)\otimes i_*1^{\Prism}_Z$$
induced by the natural map $\Psi^\Prism_S(i_*1_Z^{\rm mot})\rightarrow i_*1_Z^\Prism$.
Here, we denote  $1_Z^{\rm mot}$ and $1_Z^\Prism$ for the units in $\msp(Z)$ and $\prismcrys^\solid(Z)$, respectively. It follows that we just need to show the equivalence of $\theta^\Prism$ for $i^*M(U)=i^*M(S)=1_Z^{\rm mot}$, i.e., to show the equivalence of the following map 
$$\theta^\Prism:\Psi^\Prism_S(i_*1_Z^{\rm mot})\rightarrow i_*1_Z^\Prism.$$
Recall that the solid prismatic crystals have descent under  $p^\infty$-root covers, c.f., \cite[Corollary 3.6.3]{kipp2026sixfunctorformalismsyntomiccohomology}. Let $q:R\rightarrow R'$ be a $p^\infty$-root cover such that $(R')^\wedge_p$ is semiperfectoid. The base change $q':A\rightarrow R'\otimes_RA=:A'$ is also a $p^\infty$-root cover, and its $p$-completion is semiperfectoid. The descendability implies conservativity, and it turns out that the equivalence of $\theta^\Prism$ is equivalent to the equivalence of the following map 
$$q^*\theta^\Prism:q^*\Psi^\Prism_S(i_*1_Z^{\rm mot})\rightarrow q^*i_*1_Z^\Prism.$$
By the base change formula for pushforwards along closed immersions for prismatic crystals, and the commutativity of $\Psi^\Prism$ and  base changes, we reduce to the case where $R$ and $A$ are semiperfectoid. 
Applying Lemma\autoref{hgfdfdszsXcxdffdcx} and  Lemma\autoref{dsfasdfgfcxz}, we can replace the source category
with $\Mod_{\mathbf E^\Prism_Z}\msp(Z)$, and therefore replace $1^{\rm mot}_Z$ with $\mathbf{E}_Z^\Prism$.
As $\mathbf{E}_Z^\Prism$ is a unit in $\Mod_{\mathbf E^\Prism_Z}\msp(Z)$, we still denote it as $1^{\rm mot}_Z$.
Let $\Phi^\Prism_S:\prismcrys^\Prism(S)\rightarrow \Mod_{\mathbf E^\Prism_S}\msp(S)$ be the right adjoint of $\Psi^\Prism_S$.
The object $i_*1_Z^{\rm mot}$ is the image of $i_* 1^\Prism_Z$ under $\Phi^\Prism_S$, and this defines a map $$\theta^\Prism:\Psi^\Prism_S(i_*1^{\rm mot}_Z)\simeq\Psi^\Prism_S\circ\Phi^\Prism_S(i_*1^\Prism_Z)\rightarrow i_*1^\Prism_Z.$$
We observe that $i_*1_Z^\Prism$ is lying in the subcategory of $\prismcrys^\solid(R)$ generated by the unit under colimits. In order to show that $\theta^\Prism$ is an equivalence, it suffices to show that the functor $\Phi^\Prism_S$ preserves colimits after restricting to the subcategory of $\prismcrys^\solid(R)$ generated by the unit.  This is given by Lemma\autoref{dfcgbvcfxdzsZxcds}.
\\
The same argument as above shows that the map $\Psi^\cN$ is also a map of motivic geometries, and 
it is easy to see that the only remaining task is to show that $\Psi_S^{\rm syn}$ preserves pushforward along closed immersions when $R$ is semi-perfectoid. By the construction of the six-functor formalism $\mathbf{Gauge}_\Prism^\solid$, the map $\Psi^\cN:\msp\rightarrow\textbf{Gauge}_\Prism^\solid$ factors through $\textbf{F-Gauge}_\Prism^\solid$. Indeed, fix a derived scheme $B$ and a smooth $B$-scheme $f:U\rightarrow B$. The representable object $f_\sharp 1_U$ in $\textbf{Gauge}_\Prism^\solid(B^\wedge_p)$ is obtained  by pulling back the object $f_\sharp 1_U$ in $\textbf{F-Gauge}_\Prism^\solid(B^\wedge_p)$ along the covering map $q_B:B^{\cN,\solid}\rightarrow B^{\rm syn,\solid}$. We can form the following commutative diagram
$$\begin{tikzcd}   & \msp(S) \arrow[ld, "\Psi_S^{\rm syn}"'] \arrow[rd, "\Psi^{\cN}_S"] &                                 \\
\textbf{F-Gauge}_\Prism^\solid(S) \arrow[rr, "q_S^*"] &                                                                 & \textbf{Gauge}_\Prism^\solid(S)
\end{tikzcd}$$
As the map $q_S:S^{\cN,\solid}\rightarrow S^{\rm syn,\solid}$ is a covering map in the $!$-topology of analytic stacks, the functor $q_S^*$ is conservative and symmetric monoidal. 
Applying Lemma\autoref{hgfdfdszsXcxdffdcx} again, the above commutative diagram induces the following one
$$\begin{tikzcd}
\Mod_{\mathbf E_S^{\rm syn}}\msp(S) \arrow[d, "\Psi^{\rm syn}_S"'] \arrow[r, "{\rm BC}_S"] & \Mod_{\mathbf E_S^{\cN}}\msp(S) \arrow[d, "\Psi^{\cN}_S"] \\
\textbf{F-Gauge}_\Prism^\solid(S) \arrow[r, "q_S^*"]                                       & \textbf{Gauge}_\Prism^\solid(S)                          
\end{tikzcd}$$
By abuse of notation, we still denote the realization functors as $\Psi^{\rm syn}_S$ and $\Psi^{\cN}_S$, respectively. So, we have to show that the map $q_S^*\Psi^{\rm syn}_S(i_*1_Z^{\rm mot})\rightarrow q_S^*i_*1_Z^{\rm syn}\simeq i_*1_Z^{\cN}$ is an equivalence. Since $\Psi^\cN_S$ commutes with $i_*$, it
suffices to show that the following diagram
commutes
$$\begin{tikzcd}
\msp(Z) \arrow[d, "i_*"'] \arrow[r, "(-)\otimes \mathbf E_Z^{\rm syn}"] & \Mod_{\mathbf E_Z^{\rm syn}}\msp(Z) \arrow[d, "i_*"'] \arrow[r, "{\rm BC}_Z"] & \Mod_{\mathbf E_Z^{\cN}}\msp(Z) \arrow[d, "i_*"] \\
\msp(S) \arrow[r, "(-)\otimes \mathbf E_S^{\rm syn}"]                   & \Mod_{\mathbf E_S^{\rm syn}}\msp(S) \arrow[r, "{\rm BC}_S"]                   & \Mod_{\mathbf E_S^{\cN}}\msp(S)                 
\end{tikzcd}$$
 The left-most square and the outer square are commutative because of Lemma\autoref{dsfasdfgfcxz}. We deduce that the natural transformation ${\rm BC}_S i_*\rightarrow i_*{\rm BC}_Z$ is an equivalence after restricting to the class of compact generators having the form $M(U)\otimes \mathbf E_Z^{\rm syn}$, where $U$ runs over smooth schemes lying over $Z$. Since all the functors in the diagram preserve
colimits, the right-hand square also commutes.\\
The proof is complete.
\end{proof}
In the following three lemmas, we always let $S=\spec R$, $Z=\spec A$, and $i:\spec A\rightarrow\spec R$ be a closed immersion.
\begin{lem}\label{dsfasdfgfcxz}
    Assume that $R^\wedge_p$ is semiperfectoid; then the natural maps of motivic spectra $i^*\mathbf{E}^\Prism_S\rightarrow \mathbf{ E}^\Prism_Z$, $i^*\filn^\bullet\mathbf{E}^{\Prism}_S\rightarrow \filn^\bullet\mathbf{ E}^{\Prism}_Z$, 
    $i^*\mathbf{E}^{\rm Fil\Prism}_S\rightarrow \mathbf{ E}^{\rm Fil\Prism}_Z$
    and  $i^*\mathbf{E}_S^{\rm syn}\rightarrow \mathbf{ E}_Z^{\rm syn}$ are equivalences.
\end{lem}
\begin{proof}
For the sake of simplicity of notation, we assume that $R=R^\wedge_p$, $A=A^\wedge_p$, and all arguments are formed in $p$-adic formal geometries. Choose a surjective map $R_0\rightarrow R$ from a perfectoid ring $R_0$. For any $R$-algebra $C$, the absolute prismatic cohomology $\Prism_{C}$ is canonically equivalent to the relative prismatic cohomology $\Prism_{C/\mathbb A_{\rm inf}(R_0)}$. In this way, applying the affineness of the relative prismatic stack, c.f., \cite[Theorem 7.17]{bhatt2022prismatizationpadicformalschemes}, we have that 
 $C^\Prism\simeq\spf\Prism_C$, where the topology used here is the $(p,I)$-topology, and the prismatization is the algebraic prismatization of Bhatt-Lurie. In particular, if $\Prism_C$ is either eventually connective or eventually coconnective, the $\infty$-category of algebraic prismatic crystals is canonically equivalent to $\mathbf{D}(\Prism_C)^\wedge_{(p,I)}$. Moreover, if $C$ is a smooth algebra lying over $A$, the Breuil-Kisin twisted prismatic cohomology $\Prism_C\{n\}$ for some $n$ and the Nygaard filtration $\filn^\bullet\Prism_C\{n\}$ can be computed by taking the left Kan-extension  from the restriction of smooth $R$-algebras. It follows that the 
 first three maps are
 equivalences. The remaining  equivalence
can be deduced from Remark\autoref{dsnbbvxcbcxzxfc}.
\end{proof}
\begin{rmk}
Assume that $R^\wedge_p$ is semiperfectoid. By the K{\"u}nneth formula for prismatic cohomology and the  Nygaard filtration, one can show that 
 the motivic spectrum $i_*\mathbf{E}^\Prism_Z\in\msp(S)$ is canonically equivalent to 
$(\mathbf{E}^\Prism_S\otimes_{\Prism_{R^\wedge_p}}\Prism_{A^\wedge_p})^\wedge_{(I,p)}$ and the filtered motivic spectrum $i_*\filn\mathbf{E}_Z^{\Prism}\in\fil\msp(S)$ is canonically equivalent to $(\filn^\bullet\mathbf{E}^{{\Prism}}_S\otimes_{\filn^\bullet\Prism_{R^\wedge_p}}\filn^\bullet\Prism_{A^\wedge_p})^\wedge_{(p,I)}$. Here, $I$ is the Hodge-Tate ideal.
\end{rmk}
\begin{lem}\label{dfcgbvcfxdzsZxcds}
 Assume that $R^\wedge_p$ is semiperfectoid. Let $f:R\rightarrow A$   be a classically finitely generated algebra\footnote{i.e., $\pi_0 R\rightarrow\pi_0 A$ is finitely generated.}. Consider the maps $q^\Prism:A^{\Prism,{\solid}}\rightarrow A^{\Prism,{\rm lp}}$ and $q^\cN:A^{\cN,\solid}\rightarrow A^{\cN,{\rm lp}}$. Then, the induced pushforwards 
 $$q^\Prism_*:\prismcrys^{\solid}(A^\wedge_p)\rightarrow\prismcrys^{\rm lp}(A^\wedge_p), {\ } q^\cN_*:\mathbf{Gauge}_\Prism^\solid(A^\wedge_p)\rightarrow \mathbf{Gauge}_\Prism^{\rm lp}(A^\wedge_p)$$
 preserve colimits on the subcategories generated by units under colimits.
\end{lem}
\begin{proof}
The proofs of the two assertions are similar, and we will prove it for the prismatic cohomology. 
For the simplicity of the notation, we assume that $R=R^\wedge_p$ and work with the derived geometry. Therefore, let $A$ be  $p$-completely classically finitely generated over $R$.
    Fix a surjective map $R[x_1,x_2,...,x_n]^\wedge_p\rightarrow A$, and denote by $f_i$ the image of $x_i$ in $\pi_0 A$. It follows that we have a $p^\infty$-root cover $A\rightarrow A^0:=A[f_1^{1/p^\infty},f_2^{1/p^\infty},...,f_n^{1/p^\infty}]^\wedge_p$. The finiteness of $A$ over $R$ implies that the map $\Prism_A\rightarrow\Prism_{A^0}$ is descendable by \cite[Lemma 8.6]{bs}. Let $A^\bullet$ be the {\v C}{e}ch  nerve of the map $A\rightarrow A^0$. This gives rise to a commutative diagram of $\infty$-categories
    $$\begin{tikzcd}
\mathbf{D}^\solid(\Prism_{A^\bullet}) & \mathbf{D}^{\rm lp}(\Prism_{A^\bullet}) \arrow[l, "{q^{\Prism,*}}"'] \\
\prismcrys^{\solid}(A) \arrow[u]      & \prismcrys^{\rm lp}(A) \arrow[u] \arrow[l, "{q^{\Prism,*}}"']       
\end{tikzcd}$$
where, for any $\bullet\in\Delta$, the pushforward $q^\Prism_*:\mathbf{D}^\solid(\Prism_{A^\bullet})\rightarrow \mathbf{D}^{\rm lp}(\Prism_{A^\bullet})$
right adjoint to $q^{\Prism,*}$
is just the forgetful functor and therefore is colimit-preserving. Observe that this functor preserves units on both sides.
By  the $p^\infty$-roots descent of prismatic crystals, we know that vertical functors are limit functors.
Moreover, for any $k:\langle i\rangle\rightarrow \langle j\rangle$ in $\Delta$, the following diagram 
$$\begin{tikzcd}
\mathbf{D}^\solid(\Prism_{A^i}) \arrow[d, "k^*"'] \arrow[r, "q^\Prism_*"] & \mathbf{D}^{\rm lp}(\Prism_{A^i}) \arrow[d, "k^*"] \\
\mathbf{D}^\solid(\Prism_{A^j}) \arrow[r, "q^{\Prism}_*"]                 & \mathbf{D}^{\rm lp}(\Prism_{A^j})               
\end{tikzcd}$$
is commutative.
We then reduce the proof to the following general category theory result:
Let $\phi:I\rightarrow\Fun(\Delta^1,\alg(\prl))$ be a diagram that corresponds to a diagram of colimit-preserving symmetric monoidal functors $F_i:\CC_i\rightarrow \DD_i$, such that:
\begin{enumerate}
    \item For any $i\in I$, $F_i$ admits a colimit-preserving right adjoint $G_i$;
    \item The functor $G_i$ preserves units;
    \item For any map $f:i\rightarrow j$ in $I$, the diagram
$$\begin{tikzcd}
\DD_i \arrow[r, "G_i"] \arrow[d, "\phi(f)"'] & \CC_i \arrow[d, "\phi(f)"] \\
\DD_j \arrow[r, "G_j"]                       & \CC_j                     
\end{tikzcd}$$
induced by the adjunction is commutative.
\end{enumerate}
Then, the colimit $G:=\colim^{\prl}G_i:\cD:=\colim^{\prl}\cD_i\rightarrow\colim^{\prl}\CC_i=:\CC$ preserves  colimits after restricting to the subcategory $\cD'\subset \cD$ generated by the unit $1_{\cD}\in\cD$ under colimits. The proof is standard and is left to the reader.
\end{proof}
\begin{lem}\label{hgfdfdszsXcxdffdcx}
 Assume that $R^\wedge_p$ is semiperfectoid. We have that 
\begin{enumerate}
    \item 
The functor
$$\Psi^{\Prism}_R:\msp(R)\rightarrow\prismcrys^\solid(R^\wedge_p)$$ functorially factors through the base change $\msp(R)\rightarrow\Mod_{\mathbf{E}_R^{\Prism}}\msp(R)$;
 \item 
The functor
$$\Psi^{\cN}_R:\msp(R)\rightarrow\mathbf{Gauge}_\Prism^{\solid}(R^\wedge_p)$$ functorially factors through the base change $\msp(R)\rightarrow\Mod_{\mathbf{E}_R^{\rm Fil\Prism}}\msp(R)$;
 \item 
The functor
$$\Psi^{\rm syn}_R:\msp(R)\rightarrow\mathbf{F}\textbf{-}\mathbf{Gauge}_\Prism^\solid(R^\wedge_p)$$ functorially factors through the base change $\msp(R)\rightarrow\Mod_{\mathbf{E}_R^{\rm syn}}\msp(R)$.
The base changes above are compatible with closed immersions. 
\end{enumerate}
\end{lem}
\begin{proof}
 The proofs of the three assertions are similar to one another. We will only prove the case for the prismatic cohomology.
 For the sake of simplicity of notation, we assume that $R=R^\wedge_p$, $A=A^\wedge_p$, and all arguments are formed in $p$-adic formal geometries.
 The functor $\Psi^\Prism_S$ is colimit-preserving by definition, and thus there is a right adjoint $\Phi^\Prism_S$ to it. Let us describe this functor.
The $\infty$-category $\prismcrys^\solid(R)$ is equivalent to $\mathbf{D}(\spa\Prism_R)$. Consider a solid prismatic crystal $\mathscr{F}$, which is generated by the unit $1_R^\Prism$ under colimits.
The functor $\Phi^\Prism_R$ sends $\mathscr{ F}$ to its underlying motive:
denote  $\Phi^\Prism_R(\mathscr{ F})$ by $(F,F(1),F(2),...,F(n),...)$. For a smooth algebra $f:R\rightarrow C$, the value ${\rm R\Gamma}(\spec C,F(n))$ is given by the underlying spectrum of the solid complex ${\rm R\Gamma}(1^\Prism_C,f^*\mathscr{ F})$. In particular, the image of $1^\Prism_R$ under $\Phi^\Prism_R$ is equivalent to $\mathbf{E}_R^\Prism$. It follows that the functor $\Psi^\Prism_R$ factors through the $\infty$-category of modules over $\mathbf{E}_R^\Prism.$ The base change compatibility along closed immersions is due to Lemma\autoref{dsfasdfgfcxz}.
\end{proof}

\printbibliography[heading=bibintoc,title={References}]
\end{document}